\documentclass[11pt,reqno]{amsart}
\usepackage{lmodern,amsmath,amssymb,mathtools,array}
\usepackage{microtype,xurl}
\usepackage[hidelinks]{hyperref}
\hypersetup{pdfsubject={Algebraic geometry, MSC 14M10},
 pdfkeywords={set-theoretic complete intersection, rational quartic, surface singularity},
 pdftitle={Smooth rational quartics and set-theoretic complete intersections},pdfauthor={Valjakas Djaljapayan}}
\numberwithin{equation}{section}
\newtheorem{theorem}{Theorem}[section]
\newtheorem{proposition}[theorem]{Proposition}
\newtheorem{lemma}[theorem]{Lemma}
\newtheorem{corollary}[theorem]{Corollary}
\theoremstyle{definition}
\newtheorem{question}[theorem]{Question}
\theoremstyle{remark}
\newtheorem{remark}[theorem]{Remark}
\newcommand{\CC}{\mathbb C}
\newcommand{\PP}{\mathbb P}
\newcommand{\OO}{\mathcal O}
\newcommand{\ord}{\operatorname{ord}}
\newcommand{\Sing}{\operatorname{Sing}}
\newcommand{\Supp}{\operatorname{Supp}}
\newcommand{\length}{\operatorname{length}}
\title[Rational quartics and set-theoretic intersections]{Smooth rational quartics and set-theoretic complete intersections}
\author{Valjakas Djaljapayan}
\address{Department of Mathematics, National Central University, No. 300, Zhongda Road, Zhongli District, Taoyuan City 320317, Taiwan}
\email{115281004@cc.ncu.edu.tw}
\date{}
\begin{document}
\begin{abstract}
Let $C$ be a smooth rational quartic in projective three-space over
an algebraically closed field of characteristic zero. We prove that
if two homogeneous equations cut out $C$ set-theoretically, then each
has degree at least five. In particular, no surface of degree four
admits a hypersurface section supported on $C$, regardless of the
degree of the second hypersurface. On a normal quartic containing
$C$, the difference between the class of $C$ and the hyperplane
class has infinite order. We prove this by comparing the local
corrections to adjunction with the vanishing of the gradient along
$C$ and the negative indices of the Milnor intersection forms.
For a nonnormal quartic, the geometric genus of a general plane
section is zero, one or two. In the first two cases we study descent
from the normalization, using the geometry of a rational quartic
and its double structures. In the last case the singular line gives
a conic fibration, and an intersection inequality forces a double
fibre incompatible with the lifted curve. We also show that if a normal
quintic with only Du Val singularities along $C$ admits such a
section, the least degree of the second hypersurface lies between
eight and $672$.
\end{abstract}
\maketitle

\section{Introduction}\label{sec:intro}

How small can the degrees of two equations defining a space curve
be if one only prescribes their common zero set? Consider the
smooth rational quartic
\begin{equation}\label{eq:macaulay}
 C_0=\{[s^4:s^3t:st^3:t^4]\mid [s:t]\in\PP^1\}\subset\PP^3.
\end{equation}
This is Macaulay's curve. It lies on the smooth quadric
$x_0x_3=x_1x_2$, and the quadric together with the two cubics
\[
 x_1^3-x_0^2x_2,\qquad
 x_2^3-x_1x_3^2
\]
cuts it out. On the open set $x_0\ne0$, the quadric and the first
cubic already suffice. At $x_0=0$ the same two equations leave a
whole line. The difficulty is to remove every residual component
while still using just two equations. For accounts of this problem
see \cite{HH} and \cite[Example~5.3(c)]{HPModules}.

Our bound applies to every smooth rational quartic and is uniform
in the degree of the other equation.

\begin{theorem}\label{thm:quartic_complete}
Let $k$ be an algebraically closed field of characteristic zero, and
let $C\subset\PP^3_k$ be a smooth rational quartic. If homogeneous
forms $F,G$ of positive degree satisfy $V(F,G)_{\rm red}=C$, then
\[
                         \min\{\deg F,\deg G\}\ge5.
\]
\end{theorem}

\begin{corollary}\label{cor:macaulay}
Every pair of homogeneous equations defining Macaulay's curve
\eqref{eq:macaulay} set-theoretically in characteristic zero has
both degrees at least five.
\end{corollary}

The main step in Theorem~\ref{thm:quartic_complete} is to exclude a
quartic equation paired with an equation of arbitrary degree. In
geometric terms, if $S$ is an integral quartic containing $C$, every
hypersurface
containing $C$ and meeting $S$ properly also cuts out a curve on $S$
distinct from $C$. Indeed, a proper hypersurface section on $S$
is pure of dimension one. The assertion allows the two surfaces
to have common singular points on $C$.

\subsection{Earlier results}
Craighero and Gattazzo excluded two quartic equations for the
particular curve $C_0$ in \cite{CG86}. They subsequently excluded
a cubic equation for every smooth rational quartic, with no bound
on the other degree \cite{CG89}. The cases of degrees one and two
follow from the geometry of the unique quadric through the curve
(Lemma~\ref{lem:quadric}).

A second line of work fixes the singularities of one of the two
surfaces. Boraty\'nski \cite[Corollary~3.4]{Boratynski} treated
surfaces with ordinary singularities when the curve is not contained
in the singular locus. Under this latter condition Hartshorne and
Polini \cite[Corollaries~7.9 and~7.10]{HPDiv} also allow ordinary
nodes. Their genus bound excludes the pair $(\deg C,g(C))=(4,0)$.
For a quartic surface with rational singularities, Jaffe proved that
a smooth curve cut out set-theoretically by a hypersurface must be
linearly normal \cite[Theorem~11.11]{Jaffe}. This excludes a rational
quartic, since $h^0(C,\OO_C(1))=5$. His Remark~11.10 singles out the
intersection of two normal quartics along such a curve. We use the
numbering of the preprint of \cite{Jaffe} throughout.

\subsection{The normal case}
We work over $\CC$ until the field reduction in
Section~\ref{sec:conclusion}. Call an integral surface $S$ a
\emph{carrier} of $C$ if some form $G$ of positive degree satisfies
$(S\cap V(G))_{\rm red}=C$. Such a form will be called a
\emph{companion} for $C$ on $S$. We first prove the following
statement independently of the nonnormal case.

\begin{theorem}\label{thm:normal_quartic}
No smooth rational quartic in $\PP^3_{\CC}$ has a normal quartic
carrier.
\end{theorem}

On a normal quartic $S$ containing $C$, a companion of degree $b$
would cut out $bC$ by degree. Thus the obstruction is precisely the
infinite order of $[C]-[H_S]$ in $\operatorname{Cl}(S)$, where $H_S$
is a hyperplane section (Corollary~\ref{cor:class}). Combined with
Jaffe's theorem for curves of degree greater than four, the result
gives linear normality for every smooth integral curve cut out
set-theoretically on a normal quartic
(Corollary~\ref{cor:linear_normality}).

Here is the numerical reason that quartic surfaces are accessible.
The relation $bC\sim bH_S$ fixes $C^2=4$, whereas a smooth rational
curve on a smooth quartic has self-intersection $-2$. On a resolution
the difference is accounted for by corrections $c_p$ to adjunction.
Let $r_p$ be the order of the gradient along $C$ and $\nu_p$ the
negative index of the local Milnor form. The normal bundle of $C$
and the topology of a smooth quartic impose the bounds
\[
 \sum_p c_p=6,\qquad \sum_p r_p\le9,\qquad \sum_p\nu_p\le19 .
\]
The combination $\Theta_p=\nu_p+2r_p-6c_p$ therefore has sum at
most one. Its coefficients make the contribution zero at a marked
$A_1$ or $A_2$ point and nonnegative at all rational double points.
After the ruled and K3 cases have been dealt with, one singularity
of geometric genus one remains. In Section~\ref{sec:normal} we
extract an exceptional divisor of arithmetic genus one at this
point and prove that its contribution exceeds one.

\subsection{The nonnormal case}
The normalization $\nu:T\to S$ separates the divisor problem from
the question of descent. A companion forces the reduced inverse
image of $C$ to be a single copy $C'$ of $C$. Even if a multiple of
$C'$ is a hypersurface section upstairs, the defining section still
has to descend across the conductor. In Section~\ref{sec:normalization}
we express the least possible companion degree on a fixed surface in
terms of a divisor class and local unit groups. When some power
descends, a calculation with the residue fields detects exactly
which powers descend. This distinction matters for a nonreduced
conductor.

The geometric genus of a general plane section determines the rest
of the argument. In genus zero, $T$ is a surface of minimal degree.
The projection of its rulings, or the geometry of the Veronese
surface, forces a companion of degree at most three. In genus one,
the exceptional roots of a degree-four del Pezzo surface force
$2C'\sim 2H$, with $H=\nu^*H_S$. If the resulting quadric fails to
give a quartic companion by squaring, a component of the conductor
splits. We show that the tangent planes of the double structure on
$C'$ preclude this splitting for every projection centre.

In genus two, blowing up the singular line gives a conic fibration.
The divisor of the companion can acquire up to two additional
components on this model. We bound their intersection corrections
using the rank of the exceptional lattice. Equality forces a section
to pass through a smooth point of a double fibre, which is impossible.

\subsection{Consequences for higher degrees}
Section~\ref{sec:conclusion} completes the proof and considers the
next degree. For a normal surface of degree $s$ carrying $C$, let
$i$ be the least positive integer making $iC$ Cartier. We show that
the least companion degree is $4i/s$. A normal quintic carrier
would therefore have $5\mid i$ and $i\ge10$, since $i=5$ would
produce a quartic companion. We also obtain an explicit upper bound
for the least companion degree in terms of $s$ when the surface is
normal and has only Du Val points along $C$. For $s=5$ we use the
denominators of the adjunction corrections to bound the least
companion degree by $672$ in this case
(Proposition~\ref{prop:quintic-bound}). A uniform bound for the
smaller defining degree in the unrestricted problem remains open.

\section{Geometry and the conormal divisor}\label{sec:geometry}

\begin{lemma}\label{lem:quadric}
A smooth rational quartic \(C\subset\PP^3\) lies on a unique
quadric. That quadric is smooth, and \(C\) has bidegree \((1,3)\),
up to interchanging the rulings. Moreover,
\begin{equation}\label{eq:normal}
 N_{C/\PP^3}\simeq\OO_{\PP^1}(7)\oplus\OO_{\PP^1}(7).
\end{equation}
\end{lemma}
\begin{proof}
The curve is nonplanar. Since
\(h^0(\PP^3,\OO(2))=10>h^0(C,\OO_C(2))=9\), it lies on a
quadric. Two independent quadrics would have no common component
and their complete intersection of degree four would equal \(C\),
contradicting its genus. A reducible quadric cannot contain a
nonplanar integral curve.

Suppose that the quadric is a cone. If \(C\) passes through its
vertex \(p\), projection from \(p\) maps \(C\) to the smooth plane
conic of rulings. Planes through \(p\) have exactly one simple
base point on \(C\). Embedded smoothness gives a linear form of
order one at \(p\). Removing that point leaves a line bundle of
degree \(3\), which cannot be pulled back from the conic's
degree-two hyperplane bundle. If \(C\) avoids the vertex, use the
resolution \(\mathbb F_2\), with negative section \(E\), fibre \(f\),
and hyperplane class \(E+2f\). Its strict transform has class
\(aE+4f\). Disjointness from \(E\) forces \(a=2\).
Adjunction then gives genus one, again a contradiction.

On the smooth quadric, degree and genus give
\(a+b=4\), \((a-1)(b-1)=0\), hence bidegree \((1,3)\).
The normal-bundle assertion follows from
\cite[Theorem 4]{EV}. The splitting of a smooth rational degree-\(n\)
space curve is
\(\OO_{\PP^1}(2n-1-e)\oplus\OO_{\PP^1}(2n-1+e)\), with
\(0\le e\le n-4\). At \(n=4\) this is \eqref{eq:normal}.
\end{proof}

\subsection{The derivative along the curve}
From now on let $F$ be a quartic form defining $S=V(F)$ and
$b=\deg G$. Denote the ideal sheaf of $C$ in $\PP^3$ by
$\mathcal I_C$. When $F$ vanishes on $C$, its class modulo
$\mathcal I_C^2$ defines the normal derivative
\[
 \partial_C F\in H^0\bigl(C,(\mathcal I_C/\mathcal I_C^2)(4)\bigr)
              =H^0(C,N^\vee_{C/\PP^3}(4)).
\]
If this section is nonzero, its zero scheme is an effective divisor
$Z_F$ on $C$. In a local frame the ideal of $Z_F$ is generated by
the two entries of $\partial_C F$.

\begin{lemma}\label{lem:carrier}
If $V(F,G)_{\rm red}=C$ for a smooth rational quartic $C$ and
$b>0$, then $F$ is irreducible and $S$ is smooth at the generic
point of $C$. On the smooth locus of $S$ the divisor of $G|_S$
is the restriction of $bC$.
\end{lemma}
\begin{proof}
The forms have no common factor. Every irreducible factor of $F$
defines a surface whose proper intersection with $V(G)$ is a
nonempty curve supported on $C$. Thus each such factor vanishes
on $C$. Let $q$ define the unique quadric $Q$ of
Lemma~\ref{lem:quadric}. If $q$ divided $F$, then $G|_Q$ would
have a divisor of bidegree $(b,b)$ supported on a curve of bidegree
$(1,3)$. This is impossible. Every factor of $F$ therefore has
degree at least three, which forces irreducibility.

If $F$ had order at least two at the generic point of $C$, then
$F|_Q$ would vanish along $2C$. The residual divisor would have
bidegree $(4,4)-2(1,3)=(2,-2)$, which is not effective.
Thus $\partial_C F$ is generically nonzero. By B\'ezout the
intersection has degree $4b$, so its multiplicity along $C$ is $b$.
\end{proof}

\begin{lemma}\label{lem:degree}
Under the assumptions of Lemma~\ref{lem:carrier},
\begin{equation}\label{eq:d}
    \Supp Z_F=C\cap\Sing S,\qquad \deg Z_F\le9.
\end{equation}
\end{lemma}
\begin{proof}
By \eqref{eq:normal} the section $\partial_C F$ is represented
by two binary forms of degree $16-7=9$, at least one of which is
nonzero. Their greatest common divisor defines $Z_F$. Since $F$
vanishes identically on $C$, the tangent derivative vanishes, so
the normal derivative detects exactly the singular points of $S$
on $C$.
\end{proof}

At a point of $C$ with analytic coordinates $(x,y,t)$ in which
$C$ is given by $x=y=0$, write $F=xU+yV$. The multiplicity of
$Z_F$ is
\[
 \min\{\ord_t U(0,0,t),\ord_t V(0,0,t)\}.
\]
This is also the order of the Jacobian ideal of $F$ restricted to
$C$, a description we shall use after changing coordinates.

\section{Intersection corrections and the normal quartic obstruction}\label{sec:normal}

Throughout this section $S$ is an integral
normal quartic and $C\subset S$ is a smooth rational quartic admitting
a companion equation $G$ of degree $b$. Write $H_S=\OO_S(1)$.
By Lemma~\ref{lem:carrier}, $bC\sim bH_S$ as Weil divisors, so $C$ is
$\mathbb Q$-Cartier and $C^2=4$. All intersections of
$\mathbb Q$-Cartier divisors on a normal surface are taken on a resolution.

\subsection{Three intersection estimates}
For a resolution $\pi:M\to S$, put
\[
 \pi^*C=\widetilde C+Z,\qquad K_M=\pi^*K_S+A.
\]
Here $Z$ and $A$ are exceptional rational divisors (the latter is the
relative canonical divisor). The proper transform of a smooth curve
under a proper birational surface morphism is isomorphic to the curve. Indeed, the induced morphism of integral curves is proper and birational, hence
finite, and its target is normal. For each singular point $p$ write
$Z_p,A_p$ for the parts supported over $p$ and set
\begin{equation}\label{eq:correction}
 c_p=(Z_p-A_p)\widetilde C.
\end{equation}
In particular $c_p=0$ if $p\notin C$. To see that $c_p$ is intrinsic,
blow up a point by $\rho$ with exceptional curve $F_0$. The new
relative canonical divisor is $\rho^*A+F_0$, and the new correction
divisor for $C$ is $\rho^*Z+\epsilon F_0$, where $\epsilon=1$ at a
point of $\widetilde C$ and $\epsilon=0$ elsewhere. In the latter case
$F_0$ misses the new strict transform. The projection formula and passage
to a common resolution give the assertion.

Let $r_p$ be the minimum of the orders of the three local partial
derivatives of a defining equation along the smooth germ $C$ at $p$,
and set $r_p=0$ off $C$. The order is invariant under analytic coordinate
changes and multiplication of the equation by a unit. It is the
conormal order in Lemma~\ref{lem:degree}.
Let $\nu_p$ be the negative index of the real intersection form of the
local Milnor fibre at $p$. The isolated hypersurface singularities have
Milnor number $\mu_p$ and geometric genus $p_g(S,p)$. Durfee's identity
\cite[Proposition~3.1]{Durfee1978} states
\begin{equation}\label{eq:durfee}
 \nu_p=\mu_p-2p_g(S,p).
\end{equation}
In particular it is unnecessary to suppose that the local Milnor
form is nondegenerate.

\begin{lemma}[Global estimates]\label{lem:budgets}
Under the above assumptions,
\begin{equation}\label{eq:budgets}
 \sum_p c_p=6,\qquad \sum_p r_p\le9,\qquad \sum_p\nu_p\le19.
\end{equation}
\end{lemma}
\begin{proof}
Since $K_S\sim0$ by hypersurface adjunction, the projection formula
and smooth-curve adjunction give
\[
 4=\widetilde C^2+Z\widetilde C,\qquad
 -2=\widetilde C^2+A\widetilde C.
\]
Subtracting proves the first identity. The second is
Lemma~\ref{lem:degree}. For the third, choose disjoint sufficiently
small Milnor balls at the singularities and a general one-parameter
quartic smoothing. The perturbing section can be chosen nonzero at
all of the singular points, so locally, after multiplying the
original equation by a unit, this family is a Milnor smoothing.
The local fibres embed in the smooth quartic. Negative definite
subspaces of their real homology retain their intersection forms and
are pairwise orthogonal. Thus their direct sum injects by
nondegeneracy. A smooth quartic is a K3 surface and its real intersection
form has negative index $19$. This proves the last inequality.
\end{proof}

Put
\begin{equation}\label{eq:theta}
 \Theta_p=\nu_p+2r_p-6c_p.
\end{equation}
Then $\sum_p\Theta_p\le1$ by \eqref{eq:budgets}.

\begin{lemma}[Marked rational double points]\label{lem:ade}
At a Du Val point on a smooth embedded curve,
\[
 \Theta\ge0,\qquad c\le\mu/2,
\]
with equality in the second inequality only at a marked $A_1$ point.
At a Du Val point off the curve $\Theta=\mu>0$.
\end{lemma}
\begin{proof}
The classification of smooth marked Du Val pairs and their equations
is given in \cite[Theorem~4.1 and Proposition~5.2]{Jaffe}.
The correction is the corresponding inverse positive Cartan diagonal
entry, since the resolution is crepant and the proper transform
meets its marked component once and no other component. The entries
appear in the table, with surface type $A_{n-1}$ in the first row.
\[
\begin{array}{c|c|c|c}
 \text{mark}&\mu&r&c\\\hline
 A_{n-1,j}\ (1\le j\le n/2)&n-1&j&j(n-j)/n\\
 D_{n,1}\ (n\ge4)&n&2&1\\
 D_{n,n}\ (n\ge5)&n&\lfloor n/2\rfloor&n/4\\
 E_{6,1}&6&2&4/3\\
 E_{7,1}&7&3&3/2
\end{array}
\]
All $D_4$ markings are equivalent, and no smooth curve passes
through an $E_8$ point. For example, the $A$ equation in coordinates
with the curve $(u,v)=(0,0)$ and parameter $t$ can be written
$uv+ut^j+vt^{n-j}=0$. For the remaining rows one may use
\[
\begin{array}{c|l}
 D_{n,1}&v^2+t^2u+u^{n-1}\\
 D_{2j,2j}&v^2+2it^j u+tu^2\\
 D_{2j+1,2j+1}&v^2+2it^j v+tu^2\\
 E_{6,1}&v^2+2it^2v+u^3\\
 E_{7,1}&v^2+u^3+ut^3.
\end{array}
\]
These give the indicated gradient orders. In the $A$ row,
\[
 \Theta=n-1-4j+6j^2/n.
\]
For $j=1$ this equals $(n-2)(n-3)/n$. For $j\ge2$, the
arithmetic--geometric mean inequality gives
$\Theta\ge(2\sqrt6-4)j-1>0$. The other rows give respectively
$n-2$, $n+2\lfloor n/2\rfloor-3n/2$, $2$, and $4$, all positive.
For the correction bound in type $A$, $c\le n/4\le(n-1)/2$,
with equality possible only for $n=2$. In the other rows the
correction bound is strict by inspection.
\end{proof}

\subsection{A genus-one extraction}
The following calculation applies to ordinary and weighted blowups,
without classifying the residual ADE configurations.

\begin{lemma}[Extraction formula]\label{lem:extract}
Let $(S,O)$ be an isolated hypersurface singularity of dimension two with
$p_g(S,O)=1$. Suppose a proper birational extraction $\sigma:S'\to S$
is an isomorphism away from $O$. Assume $S'$ is normal and Gorenstein
near the exceptional locus and has an effective Cartier exceptional divisor
$E=\sum_i m_i R_i$ with full exceptional support, satisfying
\begin{equation}\label{eq:extractass}
 h^1(E,\OO_E)=1,\qquad K_{S'}=\sigma^*K_S-E.
\end{equation}
Then the residual singularities $P$ on $E$ are Du Val, and
\begin{equation}\label{eq:extractnu}
 \nu_O=9+E^2+\chi(E_{\mathrm{red}})+\sum_P\mu_P,
\end{equation}
where $\chi$ denotes the topological Euler characteristic.
Suppose additionally that a smooth marked curve with a Cartier
multiple passes through $O$, its lift $C'$ is smooth, and $EC'=1$.
Set $B=(-R_iR_j)$, $v_i=C'R_i$, $Q=v^tB^{-1}v$, with rational
intersections on $S'$. Let $(c',r',\nu')$ be the marked invariants
at the unique point $P_C$ of $C'\cap E$, taken to be zero if
$S'$ is smooth there. Then
\begin{equation}\label{eq:extractc}
 c=c'+1+Q.
\end{equation}
If $r\ge r'+k$, it follows that
\begin{equation}\label{eq:extracttheta}
 \Theta_O\ge\Theta'+3+E^2+\chi(E_{\mathrm{red}})+2k-6Q
                  +\sum_{P\ne P_C}\mu_P.
\end{equation}
\end{lemma}
\begin{proof}
Work over a sufficiently small Stein representative of the germ.
The exact sequence for the Cartier divisor $E$ gives a surjection
$H^1(S',\OO_{S'})\to H^1(E,\OO_E)$, since the higher direct images
in degree two vanish for a proper morphism with fibres of dimension
at most one. If $\tau:M'\to S'$ is a resolution, Leray gives
\[
 1=p_g(S,O)=h^1(S',\OO_{S'})+\sum_P p_g(S',P).
\]
Thus $p_g(S',P)=0$. Rational Gorenstein surface singularities are
Du Val. Resolve them crepantly. The relative canonical square on
this resolution equals $E^2$. Replacing each residual singular point
by its ADE tree increases the Euler characteristic of the exceptional
support by $\mu_P$. Laufer's formula for isolated complete intersections
\cite[Theorem~2.2]{Durfee1978} is
\[
 \mu_O=12p_g+K_{\rm rel}^2+\chi(E_{\rm full,red})-1.
\]
This holds on the chosen resolution as further blowups to make
the exceptional locus a good divisor increase $\chi$ and decrease
$K_{\rm rel}^2$ by one at each step. Equation \eqref{eq:durfee} now
implies \eqref{eq:extractnu}.

The rational intersection matrix of the $R_i$ is negative definite,
by negative definiteness on a full resolution and pullback of the
$R_i$ (they are $\mathbb Q$-Cartier on $S'$). Distinct curves have
nonnegative rational intersections, with strict positivity at an
actual intersection, by the inverse Cartan matrices of residual
singularities. In particular $v_i\ge0$ and $\sum m_iv_i=1$.
Write $\sigma^* C=C'+\sum a_i R_i$. Intersecting with each exceptional
component gives $Ba=v$. Write $\tau^*C'=\widetilde C+Z'$ on the crepant
resolution. The full correction divisor $Z-A$ over $O$ is then
$Z'+\tau^*(E+\sum a_i R_i)$. Here $Z'\widetilde C=c'$ because
$\widetilde C$ can meet the exceptional set of $\tau$ only over $P_C$.
By the projection formula,
\[
 c-c'=\left(E+\sum a_iR_i\right)C'=1+v^tB^{-1}v.
\]
Substituting in \eqref{eq:theta} proves \eqref{eq:extracttheta}.
\end{proof}

\begin{lemma}[A matrix bound]\label{lem:matrix}
In the setting of Lemma~\ref{lem:extract}, suppose that
$-ER_i=d_i>0$ and $m_i d_i\ge1$ for all $i$. If the support of
$E$ is connected and has at least two prime components, then $Q<1$.
If $E=mR$ has one prime component, then $Q=1/(md)$ where $d=-ER$.
\end{lemma}
\begin{proof}
Let $D=\operatorname{diag}(m_i)$, $u=Dv$, $A_0=DBD$. We have
$Bm=d$, so $A_0$ has the decomposition
\[
 A_0=\operatorname{diag}(m_id_i)+L,
\]
where $L$ is the graph Laplacian with weights $m_im_j R_iR_j$.
Its graph is connected because actual intersections contribute
positive rational intersections. Thus $A_0\succeq I$ and
$u_i\ge0$, $\sum u_i=1$. Every diagonal entry of $A_0^{-1}$ is
strictly below one. Indeed $I-A_0^{-1}\succeq0$, so equality at $i$
would imply $A_0e_i=e_i$, impossible at a vertex of positive valency.
Convexity of the quadratic form on the simplex gives
$Q=u^tA_0^{-1}u\le\sum_i u_i (A_0^{-1})_{ii}<1$. The one-component
formula follows directly from $Bm=d$ and $mv=1$.
\end{proof}

\subsection{Double points of a quartic}
We next show directly that all relevant double points admit the
extraction just studied. This avoids a classification of non-simple
quartic singularities.

\begin{lemma}\label{lem:order}
An isolated quadratic-rank-one double point of an integral normal
quartic has an analytic equation $x^2+g(y,z)=0$ with
$3\le\ord_0g\le5$.
\end{lemma}
\begin{proof}
In affine linear coordinates with quadratic term $x^2$, its
polynomial equation has the form
\[
 F=x^2 U(x,y,z)+x(B_2+B_3)+C_3+C_4,
\]
where $U(0)=1$ and subscripts indicate homogeneous degrees in $(y,z)$.
The parameterized holomorphic Morse lemma splits off a square, with
critical value $g=F(x_*(y,z),y,z)$ where $F_x(x_*,y,z)=0$.
Here $x_*=-B_2/2+O(3)$. If $\ord g\ge6$, comparison in degrees
three and four gives $C_3=0$, $C_4=B_2^2/4$. If $L$ is the degree-one
part of $U(0,y,z)$, the degree-five term is
\[
 B_2(-B_3/2+B_2L/4).
\]
Indeed, after substituting $x_*=-B_2/2+T_3+O(4)$, the terms linear in $T_3$ from $x_*^2+x_*B_2$ cancel. If $B_2=0$,
the polynomial $F$ is divisible by $x$, contradicting integrality.
Otherwise vanishing of the displayed term gives $B_3=B_2L/2$.
Choose a root $[a:b]$ of the nonzero binary quadratic $B_2$.
On the line $(x,y,z)=(0,at,bt)$ both $B_2,B_3$ vanish. The equations
for $C_3,C_4$ show $F$ and all three of its partial derivatives
vanish on that line. This contradicts the normality of $S$.
\end{proof}

\begin{proposition}\label{prop:double}
At an isolated double point of an integral normal quartic with
$p_g=1$, a smooth marked curve with a Cartier multiple satisfies
$\Theta_O>1$. If the point is off the curve, $\nu_O\ge6$.
\end{proposition}
\begin{proof}
By the splitting lemma, an isolated germ of quadratic rank at least
two is of type $A$ and has $p_g=0$. Thus the rank is one. Use Lemma~\ref{lem:order} and the equation $x^2+g(y,z)=0$.

First suppose $\ord g=3$. If the cubic initial form is not a cube,
it has a simple linear factor. The corresponding simple tangent
direction gives a smooth analytic branch, as is seen by blowing up
the origin in the $(y,z)$-plane. Taking that branch to be $t=0$ gives
$g=t\,u(y,t)$, where the coefficient of $y^2$ in $u$ is nonzero.
Splitting off this square with parameter $t$ gives $g=t(y^2+a(t))$.
Isolatedness forces $a(t)\ne0$. Absorbing a unit yields a $D$-type
germ, contrary to $p_g=1$. In the remaining case, Weierstrass
preparation and translation in $y$, with multiplication by a unit
absorbed in $x$, give
\[
 x^2+y^3+a(z)y+b(z)=0,
 \qquad \ord a\ge3,\quad \ord b\ge4.
\]
If $\ord b=4$, the weighted principal part $x^2+y^3+b_4z^4$
is of type $E_6$ for weights $(6,4,3)$.
If $\ord b\ge5$ and $\ord a=3$, use weights $(9,6,4)$ and the
principal part $x^2+y^3+a_3yz^3$ of type $E_7$. If $\ord a\ge4$
and $\ord b=5$, use weights $(15,10,6)$ and the $E_8$ principal
part. In each case all omitted terms have
higher weight. To justify the analytic type, let $f_0$ denote the
indicated principal part. Its Jacobian algebra is a graded complete
intersection with top weight $3\deg_w f_0-2\sum w_i$, respectively
$10,16,28$, strictly below $\deg_w f_0$. Thus each higher term can
be removed in increasing weight by a coordinate change whose
correction in each variable has higher weight than that variable.
Indeed the term is a sum of weighted homogeneous multiples of the
partials of $f_0$, so one subtracts their coefficients from the
coordinates. This achieves arbitrary finite order, which suffices
by finite determinacy for the isolated simple germs \cite{Arnold1976}.
Thus $p_g=1$ leaves
$\ord a\ge4$, $\ord b\ge6$, including identically zero coefficients.

Take the $(3,2,1)$-weighted blowup. Its exceptional scheme is the
Weierstrass curve
\[
 E=(X^2+Y^3+a_4YZ^4+b_6Z^6=0)\subset\mathbb P(3,2,1).
\]
It avoids the two quotient points of the weighted projective plane
and is integral, since a cubic polynomial in $Y$ cannot be a square.
Adjunction on the smooth locus gives $\omega_E\simeq\OO_E$.
Thus $h^1(\OO_E)=1$ and $\chi(E)\ge0$. For the latter inequality,
an integral curve of arithmetic genus one is either smooth elliptic
or rational with total delta invariant one, so normalization
identifies at most two points. The strict transform is smooth at each smooth
point of $E$ and has at most isolated singularities elsewhere. Thus
it is normal and Gorenstein near $E$. The weights give
$E^2=-6/(3\cdot2\cdot1)=-1$ and $K_{S'}=\sigma^*K_S-E$.
Indeed the exceptional normal sheaf is $\OO_E(-1)$, of degree $-1$
as the divisor $Z=0$ is a single reduced point on $E$. The pullback of the
ambient volume form has order $3+2+1-1$ along the exceptional divisor,
and the defining equation has order six. Adjunction gives the stated
discrepancy. The ambient weighted blowup is smooth along $E$ in this
case and in the next.

A smooth marked curve has $\ord z=1$, $\ord y\ge2$, $\ord x\ge3$.
First $\ord x=1$ would make $x^2$ the unique lowest term, and then
$\ord y=1$ would do the same for $y^3$. Thus $z$ is a parameter
and the equation gives $\ord x\ge3$. The lift in the $z$-chart
is smooth with $EC'=1$. In that chart $x=t^3X$, $y=t^2Y$, $z=t$,
$F=t^6\Phi$. Along $C'$ we have
\[
 F_x=t^3\Phi_X,\quad F_y=t^4\Phi_Y,\quad
 F_z=t^5(-3X\Phi_X-2Y\Phi_Y+t\Phi_t).
\]
In computing $r'$ the derivative $\Phi_t$ can be omitted, since
$\Phi_t=-X'(t)\Phi_X-Y'(t)\Phi_Y$ along the lifted curve. In
particular $r\ge r'+3$. The matrix bound gives $Q=1$,
so \eqref{eq:extracttheta} implies $\Theta_O\ge2+\chi(E)\ge2$.
If the point is off the curve, \eqref{eq:extractnu} gives $\nu\ge8$.

Now suppose $\ord g$ is four or five. Take the $(2,1,1)$-weighted
blowup. Its exceptional scheme is
\[
 E=(X^2+g_4(Y,Z)=0)\subset\mathbb P(2,1,1),
\]
where $g_4=0$ is allowed in order five. The projection to $[Y:Z]$
is finite flat of degree two with algebra
$\OO_{\PP^1}\oplus\OO_{\PP^1}(-2)$, so $h^1(\OO_E)=1$, also in
the nonreduced case. It avoids the ambient quotient point. The
normal sheaf and residue formulas give $E^2=-2$ and
$K_{S'}=\sigma^*K_S-E$. In order four $E$ is reduced and the
strict transform is smooth off its finitely many curve singularities
on $E$. In order five, the weight-one chart equation is
$X^2+t g_5(Y,1)+O(t^2)$. On the support $X=t=0$ it can be singular
only at a root of the nonzero binary quintic $g_5$. The other
weight-one chart treats the point at infinity. Thus $S'$ is again
normal Gorenstein. Lemma~\ref{lem:extract} applies.

A smooth curve has $\ord x\ge2$ and at least one of $y,z$ is a
parameter. In the chart using that parameter $t$, the lifted curve
is smooth and $EC'=1$. With $x=t^2X,y=tY,z=t,F=t^4\Phi$ the chain
rule gives $F_x=t^2\Phi_X$, $F_y=t^3\Phi_Y$ and
$F_z=t^3(-2X\Phi_X-Y\Phi_Y+t\Phi_t)$ along the curve.
Thus $r\ge r'+2$. If $E$ is integral, $Q=1/2$ and
$\chi(E)\ge0$. Hence $\Theta_O\ge2+\chi(E)$.
If $g_4=0$, $E=2R$ with $R\simeq\PP^1$, $-ER=1$, so $Q=1/2$ and
$\chi(E_{\rm red})=2$ give $\Theta_O\ge4$. If $E$ is reduced and
reducible, $g_4$ is a square up to scalar and $E=R_1+R_2$ consists
of two copies of $\PP^1$, meeting at one or two distinct points.
Here $-ER_i=1$ and Lemma~\ref{lem:matrix} gives $Q<1$. As
$\chi(E)\ge2$, \eqref{eq:extracttheta} gives
$\Theta_O\ge5+\chi(E)-6Q>1$. The marked residual terms are
nonnegative by Lemma~\ref{lem:ade} in every case. If the point is
off the curve, \eqref{eq:extractnu} gives $\nu\ge7$.
\end{proof}

\subsection{Triple points}
\begin{proposition}\label{prop:triple}
At a triple point of an integral normal quartic with $p_g=1$,
a smooth marked curve with a Cartier multiple satisfies $\Theta_O>1$.
If the point is off the curve, $\nu_O\ge6$.
\end{proposition}
\begin{proof}
At a triple point the affine equation is $F=f_3+f_4$ with
homogeneous terms of the indicated degrees. Their homogenization
$x_0 f_3+f_4$ is irreducible, so $f_3,f_4$ have no common prime
factor. The ordinary blowup has Cartier exceptional cubic
$E=(f_3=0)\subset\PP^2$ with its scheme multiplicities,
$E^2=-3$ and $K_{S'}=\sigma^*K_S-E$. It has $h^1(\OO_E)=1$ by
the plane cubic exact sequence. In each chart the equation is
$f_3(X,Y)+t f_4(X,Y)=0$. A singular point on $E$ must be a common
zero of $f_3,f_4$, of which there are finitely many. The strict
transform is a hypersurface regular in codimension one and hence
normal and Gorenstein. Apply Lemma~\ref{lem:extract}.

For a smooth marked curve choose a linear parameter $t$ along it.
The ordinary blowup lifts it smoothly, with $EC'=1$. The gradient
chain rule, using $F=t^3\Phi$, gives $r\ge r'+2$. Write
$E=\sum m_iR_i$, $d_i=\deg R_i$. Then $-ER_i=d_i$ and
$\sum m_id_i=3$. Equation \eqref{eq:extracttheta} gives
\[
 \Theta_O\ge\Theta'+4+\chi(E_{\rm red})-6Q
                    +\sum_{P\ne P_C}\mu_P.
\]
For one prime component $Q=1/3$ and $\chi(E_{\rm red})\ge0$,
so $\Theta_O\ge2$. For several prime components $Q<1$ by
Lemma~\ref{lem:matrix}. The reduced support of a plane cubic
with several components is a line and a conic, three distinct
lines, or two distinct lines with one doubled. Its Euler
characteristic is at least three except for a line meeting a
smooth conic transversely in two points. Consequently $\Theta_O>1$
whenever the Euler characteristic is at least three.

In the transverse line--conic case, if at least one crossing is
smooth on $S'$, their rational intersection $w$ is at least one.
Here
\[
 B=\begin{pmatrix}1+w&-w\\-w&2+w\end{pmatrix},\qquad
 Q\le\frac{2+w}{2+3w}\le\frac35,
\]
by convexity on $v_1+v_2=1$. Thus $\Theta_O$ is at least $12/5$.
If both crossings are singular, at least one is a residual ADE
point off the lifted curve, contributing at least one to the last
sum. Since $\chi(E)=2$ and $Q<1$, the bound on $\Theta_O$ is again strictly
above one. This exhausts the reducible plane cubics, including
nonreduced ones. If the point is off the curve,
\eqref{eq:extractnu} gives $\nu_O\ge6$.
\end{proof}

\subsection{The global normal case}
\begin{proposition}[Exclusion of irrational ruled resolutions]
\label{prop:normal_ruled}
Let $S$ be an integral normal quartic and $M$ its minimal resolution.
Write $H$ for the pullback of the hyperplane class. Suppose that $S$
contains a smooth rational curve $C$ of degree at least four.
Then $M$ is either a K3 surface or a rational surface.
More precisely, every rational curve on a normal quartic whose resolution
is elliptic ruled has degree at most three, and every rational curve on a
normal quartic cone over a smooth plane quartic is a ruling line.
\end{proposition}

\begin{proof}
By \cite[Introduction, p.~941]{IshiiNakayama2004}, the alternatives to
the K3 and rational cases are an elliptic ruled surface and the
resolution of a cone over a smooth plane quartic.

In the elliptic ruled case, the Main Theorem and Theorem~1.7 of
\cite{IshiiNakayama2004} give a birational morphism $\rho:M\to X$
to a $\PP^1$-bundle $p:X\to B$ over a smooth elliptic curve.
Write $A_1=\rho_*H$, so that $(H,A_1)$ corresponds to their $(D,B)$.
For a general fibre $f$ of $p$, its inverse image $F$ on $M$ satisfies
\[
                  H\cdot F=A_1\cdot f\in\{2,3\}.
\]
Indeed the separation morphism is an isomorphism over $f$, and
$(K_X+A_1)\cdot f\ge0$ while $(2K_X+A_1)\cdot f<0$ in types C1 and C2
of \cite[\S3.3, p.~962]{IshiiNakayama2004}. The two values follow
from $K_X\cdot f=-2$.

The normalization of a rational curve has constant image in $B$
by Riemann--Hurwitz. Consequently its strict transform
$\widetilde C$ is an irreducible component of a fibre $F_b$ of
$p\circ\rho$.  Since $H$ is nef and $F_b$ is an effective divisor
containing $\widetilde C$ with positive multiplicity,
\[
        \deg C=H\cdot\widetilde C\le H\cdot F_b=H\cdot F\le3.
\]

In the cone case, \cite[Proposition~3.1 and its proof, p.~957]{IshiiNakayama2004}
give a $\mathbb P^1$-bundle over the smooth plane quartic and explicitly
give $H\cdot F=1$.  Riemann--Hurwitz again makes every rational curve
vertical.  The fibres of this bundle are irreducible, and their images
are the ruling lines.  This proves the assertion.
\end{proof}

\begin{proof}[Proof of Theorem~\ref{thm:normal_quartic}]
Proposition~\ref{prop:normal_ruled} reduces the resolution to a K3
or rational surface. In the former case $S$ has only rational double
points, and Jaffe's Theorem~11.11 \cite{Jaffe} gives linear normality,
contradicting $h^0(C,\OO_C(1))=5$. In the rational case Leray gives
\[
 \sum_{p\in\Sing S}p_g(S,p)=\chi(\OO_S)-\chi(\OO_M)=2-1=1.
\]
Thus there is a unique point $O$ of geometric genus one, with all
other singularities Du Val. The only possible multiplicities at $O$
are two, three, or four. Multiplicity four would make the quartic a
cone, excluded by Proposition~\ref{prop:normal_ruled}. Propositions
\ref{prop:double} and \ref{prop:triple} give $\Theta_O>1$ when
$O\in C$, and $\Theta_O=\nu_O\ge6$ otherwise. All other terms are
nonnegative by Lemma~\ref{lem:ade}. This contradicts the global
upper bound one in Lemma~\ref{lem:budgets}.
\end{proof}

\begin{corollary}\label{cor:class}
If $S$ is an integral normal quartic containing a smooth rational
quartic $C$, then $[C]-[H_S]$ has infinite order in $\operatorname{Cl}(S)$,
where $H_S$ denotes the hyperplane class.
\end{corollary}
\begin{proof}
If $mC\sim mH_S$ for some positive integer $m$, the effective Cartier
divisor $mC$ is the divisor of a section of $\OO_S(m)$. The restriction
map from degree-$m$ forms is surjective by the hypersurface exact
sequence. A lift gives a companion, contradicting
Theorem~\ref{thm:normal_quartic}.
\end{proof}

\begin{corollary}\label{cor:quartic_pencil}
No smooth rational quartic is the reduced intersection of two
quartic surfaces.
\end{corollary}
\begin{proof}
Suppose two quartics cut out $C$ set-theoretically. Their pencil has
base support $C$. Each nonzero member, with any independent member,
again cuts out $C$. Lemma~\ref{lem:carrier} makes every such member
integral and generically regular along $C$. A general member is
smooth away from the base support by Bertini in characteristic zero.
Its singular locus on $C$ is finite. Thus the general member is
normal by Serre's criterion, contradicting
Theorem~\ref{thm:normal_quartic}.
\end{proof}

\begin{corollary}\label{cor:linear_normality}
Every smooth integral curve that is cut out set-theoretically on a
normal quartic surface by a hypersurface is linearly normal.
\end{corollary}
\begin{proof}
For degree exceeding four this is Jaffe's Theorem~11.8 \cite{Jaffe}.
A smooth plane curve is linearly normal in $\PP^3$. For a nondegenerate
curve of degree at most four, Riemann--Roch and Clifford's inequality
show that its genus is zero or one. In genus one the degree is four
and the curve is linearly normal. In genus zero the twisted cubic is
linearly normal, while a rational quartic is excluded by the theorem.
\end{proof}

\section{Normalization and descent}\label{sec:normalization}

Suppose now that $S$ is an integral nonnormal quartic carrier of a
smooth rational quartic $C$. Let $G$ be a companion of degree $b$,
write $\nu:T\to S$ for the normalization, and put
$H=\nu^*\OO_S(1)$. Denote the proper transform of $C$ by $C'$.
A general plane cuts out an integral curve of arithmetic genus three
on $S$. By Serre's criterion the singular locus of $S$ contains a
curve, so the plane section is singular. Its inverse image on $T$
avoids the finite singular locus of $T$ and is smooth by Bertini.
It maps finitely and birationally to the plane section and hence is
its normalization. The genus of this smooth curve, called the
\emph{sectional genus}, is therefore zero, one or two.

\begin{lemma}\label{lem:unique_lift}
With the preceding notation,
\[
 \nu^{-1}(C)_{\rm red}=C'\simeq C,\qquad
 \operatorname{div}_T(\nu^*G)=bC',\qquad bC'\sim bH .
\]
In particular every point of $C$ has precisely one inverse image on $T$.
\end{lemma}
\begin{proof}
Each component of the zero scheme of $\nu^*G$ has dimension one
and maps onto $C$ by finiteness. Lemma~\ref{lem:carrier} shows that
$\nu$ is an isomorphism at the generic point of $C$, so there is
just one component. Its reduction maps finitely and birationally
to the smooth curve $C$, hence isomorphically. Intersecting the
divisor with $H$ gives the asserted coefficient since $H^2=HC'=4$.
\end{proof}

We will encounter a section $h$ on $T$ whose $b$th power comes
from $S$. In order to lower the degree of the companion, we need to
descend a smaller power of $h$. A priori this involves congruences
on the full conductor scheme, which may be nonreduced. The following
test only involves the residue fields of the branches.

\begin{lemma}[Descent of a power]\label{lem:descent}
Let $A$ be the local ring of an integral complex surface at a
codimension-one point, with residue field $K$ and finite semilocal
normalization $\overline A$. Suppose that $h\in\overline A^\times$
and $h^b\in A^\times$ for some $b>0$. Let $e>0$ be an integer. If the residues of $h^e$ in
all residue fields of $\overline A$ are the images of the same
element of $K^\times$, then $h^e\in A^\times$.
\end{lemma}
\begin{proof}
We may assume $A\ne\overline A$. The conductor $I=(A:\overline A)$
is nonzero, so $A/I$ and $\overline A/I$ are Artinian. Lift the
common residue to $a\in A^\times$ and set $v=h^e/a$. In
$\overline A/I$ the element $v-1$ belongs to the nilradical.
Choose $N$ with $(v-1)^N=0$ in this quotient. The identity
\[
              v=\sum_{j=0}^{N-1}\binom{1/b}{j}(v^b-1)^j
              \qquad\text{in }\overline A/I
\]
follows by composing the formal power series at $1$ in characteristic
zero. Since $v^b\in A^\times$, the right side comes from $A/I$.
As $I\subset A$, this implies $v\in A$, and its residue is one.
\end{proof}

We apply this test to a section $h$ of $H$ in local frames pulled
back from $S$. Changing the frame multiplies all the residues by a
common scalar in $K^\times$. The two surfaces have the same function
field, so a section $h^e$ regular downstairs in codimension one
extends to a global section of $\OO_S(e)$ by the $S_2$ property of
the hypersurface. The restriction map in
\[
 H^0(\PP^3,\OO(e))\longrightarrow H^0(S,\OO_S(e))
 \longrightarrow H^1(\PP^3,\OO(e-4))=0
\]
lifts this section to an ambient form. When $e>0$ and the zero set
upstairs is $C'$, the form is a companion by surjectivity of $\nu$.

\subsection{The least companion degree on a fixed surface}

We record a degree formula that separates the global divisor class
from the local descent conditions. Here we allow different degrees
for the curve and the surface. This is a formulation in terms of
sections of the conductor obstruction in the divisor class approach
of \cite{HPDiv}.

Let $S\subset\PP^3_{\CC}$ be an integral surface of degree $s$,
and let $C\subset S$ be a smooth integral curve of degree $d$
meeting the smooth locus of $S$. Keep the notation $\nu,T,C',H$
for the normalization, the strict transform and the pullback of
a hyperplane. Put
\[
 e=\gcd(s,d),\qquad s_0=s/e,\qquad d_0=d/e,\qquad
 \xi=s_0[C']-d_0[H]\in\operatorname{Cl}(T).
\]
At the generic point of each irreducible curve $B$ in the
nonnormal locus of $S$, write $A_B=\OO_{S,\eta_B}$ and let
$\overline A_B$ denote its normalization. Put
\[
 U_B=\overline A_B^\times/A_B^\times.
\]
This quotient can also be computed modulo the conductor $I_B$,
since $I_B$ is contained in the Jacobson radicals of both rings
and the two reduction maps on units have the same kernel $1+I_B$.

\begin{proposition}\label{prop:descent-order}
If $\xi$ has infinite order, there is no companion. Otherwise let
$m$ be its order and choose
\[
 h\in H^0(T,\OO_T(md_0H)),\qquad
 \operatorname{div}_T(h)=ms_0C'.
\]
In a local frame pulled back from $S$, let $\ell_B$ be the order
of the class of $h$ in $U_B$. A companion exists if and only if
every $\ell_B$ is finite. In that case its possible degrees are the
positive multiples of
\begin{equation}\label{eq:min-degree}
                     md_0\operatorname{lcm}_{B}\ell_B ,
\end{equation}
where the empty least common multiple is one. Each finite $\ell_B$
is the least common multiple of the orders of the pairwise ratios
of the geometric residues of $h$ over $B$.
\end{proposition}

\begin{proof}
If $G$ is a companion of degree $b$, its pullback has divisor $aC'$
by the argument of Lemma~\ref{lem:unique_lift}. Intersecting with
$H$ gives $ad=bs$, so $(a,b)=j(s_0,d_0)$ for some positive integer
$j$. In particular $j\xi=0$. Conversely, if $m\xi=0$, the effective
Weil divisor $ms_0C'$ is linearly equivalent to the Cartier divisor
$md_0H$, hence is the divisor of such a section $h$. This section is
unique up to scalar since $T$ is normal and projective. At $\eta_B$
it is a unit in a pulled-back local frame since $C\ne B$. Neither
a change of frame nor a change of scalar alters its class in $U_B$.

Necessarily $j=mu$ and $\nu^*G$ is proportional to $h^u$. At a
codimension-one point outside the nonnormal locus the normalization
is an isomorphism. At $\eta_B$ the section $h^u$ descends exactly
when its unit class is trivial. Indeed an element of $A_B$ which is
a unit in $\overline A_B$ is already a unit in $A_B$. The $S_2$
extension and lifting argument above now gives a companion precisely
for the positive exponents $u$ killing all the classes. Its zero set
is $C$ because $\nu$ is surjective and $\nu(C')=C$.
This proves \eqref{eq:min-degree}.

For the last assertion put $K=\CC(B)$. Take the residues in each of
the residue fields of $\overline A_B$ and apply all their embeddings
into a fixed algebraic closure of $K$. If $\ell_B$ is finite, the
$\ell_B$th powers of the resulting values agree. Conversely, if
their $v$th powers agree, the common value is fixed by the absolute
Galois group of $K$, hence belongs to $K^\times$. Apply
Lemma~\ref{lem:descent} with $b=\ell_B$ to see that $\ell_B\mid v$.
\end{proof}

\begin{remark}
The finiteness hypothesis in the residue assertion is essential.
For the cusp $A=K[[z^2,z^3]]\subset K[[z]]$ in characteristic zero,
the unit $1+z$ has residue one on the unique branch. Its $v$th
power has linear coefficient $v$ and belongs to $A$ for no positive
$v$. In the applications below a hypothetical companion supplies
the required power before we compare residues.
\end{remark}

\section{Plane sections of geometric genus zero}\label{nm:sec:genuszero}

\begin{theorem}\label{nm:thm:genuszero-quartic}
An integral quartic surface of sectional genus zero cannot be a
carrier of a smooth rational quartic.
\end{theorem}

\begin{proof}
Suppose there is a companion $G$. We use the notation of
Section~\ref{sec:normalization}. In particular $bC'\sim bH$,
and each point of $C$ has a unique lift.

\smallskip\noindent
\emph{The complete hyperplane system.}
The pencil of planes through a general line has four transverse
base points in the smooth locus of $S$. After resolving $T$ and
blowing up the base points we get a fibration over $\PP^1$ with
smooth rational general fibre. Each exceptional curve of the four
blowups is a section. Thus the generic fibre is a projective line
over the function field of the base, and the resolution is rational.
Leray gives $H^1(T,\OO_T)=0$. A general plane pulls back to a
smooth rational curve of $H$-degree four, so restriction to this
curve gives $h^0(T,H)=1+5=6$.

The complete system $|H|$ is base point free and defines a finite
morphism since $H$ is ample. The subsystem defining $\nu$ shows that
the morphism is birational. Its image has degree four and codimension
three in $\PP^5$. By the Del Pezzo--Bertini classification
\cite[Theorem~0.1]{EGHP}, the image is a Veronese surface, one of
the smooth scrolls $S(1,3)$ and $S(2,2)$, or the cone $S(0,4)$.
These surfaces are normal, so the morphism is an isomorphism.
The map $\nu$ is given by linear projection with centre disjoint
from $T$.

If $T$ is a cone, then $S$ is a cone over an integral plane quartic.
Let $v$ be its vertex. Projection from $v$ maps $C$ onto the plane
quartic. If $v\in C$, the planes through $v$ have a single simple
base point on $C$ by smooth embeddedness. The remaining degree
three cannot be a multiple of four. Hence $v\notin C$ and the map
to the plane quartic is birational by degrees. Take $v=[0:0:0:1]$.
Since $G(v)\ne0$, we may write
\[
 G=x_3^b+A_1(x_0,x_1,x_2)x_3^{b-1}+\cdots + A_b(x_0,x_1,x_2).
\]
Over a general point of the base this polynomial in $x_3$ has just
one root, the point of $C$ on the ruling. The root is $-A_1/b$,
forcing $C$ to lie in a plane.

\smallskip\noindent
\emph{The possible residue fields.}
In all remaining cases $T$ is smooth and rational with torsion-free
Picard group. Thus $C'\sim H$. Choose a section $h$ cutting out $C'$
and scale it so that $h^b=\nu^*G$. We shall descend either $h^2$
or $h^3$. Both conclusions are impossible. A quadratic companion
is ruled out by the bidegree $(1,3)$ on the unique smooth quadric,
and a cubic companion by Craighero and Gattazzo \cite{CG89}.

For each irreducible curve $B$ in the nonnormal locus, let $D_i$
be the prime divisors of $T$ over $B$. Set
\[
  K=\CC(B),\qquad L_i=\CC(D_i),\qquad
  d_i=[L_i:K],\qquad m_B=\sum_i d_i .
\]
In a local frame at the generic point of $B$, the section $h$ is
a unit since no $D_i$ is $C'$. We seek a single exponent valid for
all $B$ in Lemma~\ref{lem:descent}.

At each of the $\deg B$ points cut on $B$ by a general plane,
the plane section has $m_B$ branches. Indeed the residue extensions
are separable and the distinct geometric preimages belong to the
smooth normalization of the plane section. For reduced local branches $\Gamma_i$ the delta invariant is
\[
        \sum_i\delta(\Gamma_i)
         +\sum_{i<j}I(\Gamma_i,\Gamma_j),
\]
as follows by separating off one branch at a time in the local
normalization sequence. Each local intersection number is at least
one. The arithmetic genus of the plane quartic is three and its
normalization is rational, so
\[
                   \sum_B(\deg B)\binom{m_B}{2}\le 3 .
\]
Thus $m_B\le3$. If $m_B=3$, then $B$ is a line and all other
curves have $m_B=1$.

If there is just one prime over $B$, the residue $z$ of $h$ has
$z^b\in K^\times$. Its conjugates over $K$ differ from $z$ by
roots of unity in $K$. Taking the norm from $L_1$ shows that
$z^{d_1}\in K$. Hence exponent two works at all such curves with
$d_1\le2$. A single prime of degree three allows exponent three,
and all other curves then allow exponent one. We call $B$ split
when at least two distinct primes lie over it.

\smallskip\noindent
\emph{The Veronese surface.}
Here $T=\PP^2$, $H=\OO(2)$, and $2\deg D_i=d_i\deg B$ by
the projection formula. If $m_B=3$, then $\deg B=1$ would force
every $d_i$ to be even. In the split case $m_B=2$ we must have
$\deg B=2$ and both components are lines mapping isomorphically
to the conic $B$. By uniqueness of lifts, each point of $C'\cap D_1$
lies on $D_2$ and conversely. Hence both lines are tangent to the
smooth conic $C'$ at their common point, which is impossible.

\smallskip\noindent
\emph{The scrolls.}
Let $\pi:T\to\PP^1$ be the ruling. Each fibre $f_t$ maps
isomorphically to a line $\ell_t\subset S$ since $Hf_t=1$.
The map to the Grassmannian of lines has Pl\"ucker degree four.
Indeed, on $S(j,4-j)$ for $j=1,2$, the projected coordinates give
a quotient
\[
  \OO_{\PP^1}^{\oplus4}\longrightarrow \pi_*\OO_T(H)
      \simeq\OO_{\PP^1}(j)\oplus\OO_{\PP^1}(4-j).
\]
Surjectivity follows on each fibre since the coordinates give an
embedding of that fibre as a line. The determinant is the pullback
of the Pl\"ucker line bundle. The curve $C'\sim H$ meets each fibre
once, so is a section. Write $C(t)$ for its image on $\ell_t$.
Below we evaluate $h$ on vectors representing points of $\ell_t$,
using the linear form on the vector space of this line determined
by $h|_{f_t}$ and the isomorphism $f_t\simeq\ell_t$.

For a split $B$ each $D_i$ has $H$-degree $d_i\deg B\le3$. Every
horizontal $D_i$ is therefore a section. In fact, write $E_0$ for
a minimal section and $f$ for a fibre. On $S(2,2)$ one has
$E_0^2=0$ and $H=E_0+2f$, so a horizontal curve of ruling degree
$k$ has degree at least $2k$. Those of degree two form a pencil
of disjoint sections. On $S(1,3)$ we have $E_0^2=-2$ and
$H=E_0+3f$. Intersecting with $E_0$ gives degree at least $3k$
for every horizontal curve other than $E_0$. Thus $E_0$ is the
only line section and there are no conic sections on this scroll.

Two vertical components over $B$ would be disjoint fibres mapping
to the same line. A point of $B\cap V(G)$ exists since $b>0$
and would belong to $C$ with two lifts. This excludes two vertical
components. For $m_B=3$, a split into three primes would now
require at least two line sections. A split into two horizontal
primes would require a line section and a conic section. Both
possibilities have been excluded.

\smallskip\noindent
\emph{Two horizontal sections.}
Here $m_B=2$. Both sections have degree $\deg B$ and map
birationally to $B$. There cannot be two line sections, and two
disjoint conic sections would give two lifts of a point of $B\cap C$.
For degree three, $B$ cannot be planar, since the plane equation
upstairs would have to contain both cubics in a divisor of degree
four. Thus $B$ is a twisted cubic and both maps to $B$ are
isomorphisms.

Parametrize $B$ by the first section using a vector $P(t)$ of
binary cubics. Then $\ell_t$ for general $t$ is spanned by
$P(t)$ and $P(\phi(t))$ for a projective automorphism $\phi$ of
$\PP^1$. It is not the identity since $\nu$ embeds each fibre.
The restrictions of $h$, regarded on the same cubic $B$, differ
by a constant $b$th root of unity $\zeta$ because their $b$th
powers agree. Evaluating on the two vectors gives $l(t)$ and
$\zeta l(\phi(t))$ for a binary cubic $l$, using a fixed linear
representative of $\phi$. Each zero of $l$ is fixed by $\phi$,
since otherwise the corresponding point of $C$ would lift to
different ruling fibres. Thus $\phi$ preserves the zero divisor,
including multiplicities, and $l\circ\phi=c l$ for $c\ne0$.
The zero of the fibrewise linear form $h$ on the general ruling
is represented by
\[
       \zeta l(\phi(t))P(t)-l(t)P(\phi(t)).
\]
Cancelling $l(t)$ leaves forms of degree three, which cannot
parametrize the quartic $C$.

\smallskip\noindent
\emph{One fibre and one section.}
The remaining split case consists of a fibre $f_{t_0}$ above a
line $B=\ell_{t_0}$ and a section $D_1$ mapping to $B$ with
degree $\alpha=1$ or $2$. Denote this map by $t\mapsto P(t)$.
Every point of $C\cap B$ lifts to $f_{t_0}$, so $C\cap B$ consists
of $p_0=C(t_0)$ and $P^{-1}(p_0)=\{t_0\}$. If $\alpha=2$,
the map $P$ ramifies there. Since $C'D_1=HD_1=2$ and the entire
intersection is supported at the lift of $p_0$, the two sections
are tangent. At the common point $d\nu$ therefore kills the tangent to $C'$,
since it kills the tangent to $D_1$. This contradicts the embedding
of $C'$. Hence $\alpha=1$ and $P$ is an isomorphism.

The plane spanned by $B$ and $\ell_t$ defines a morphism $\psi$
from the parameter line to the pencil of planes through $B$,
after extension at $t_0$. Its degree $\beta$ is positive since
$S$ is nonplanar. In a splitting $\CC^4=V_B\oplus V'$ with
$B=\PP(V_B)$, the four mixed Pl\"ucker coordinates in
$V_B\otimes V'$ are proportional to the products of the coordinates
of $P$ and $\psi$. Those products have degree $1+\beta$ and no
base point. To see the proportionality, write a general ruling
as the span of $P(t)$ and a vector $R_B(t)+R'(t)$ in the indicated
splitting. Then $\psi(t)=[R'(t)]$ and the mixed part of the wedge is
$P(t)\otimes R'(t)$. The mixed coordinates vanish together precisely
at $t_0$, since no other fibre maps to $B$. Their common factor has
degree $4-1-\beta>0$, so $\beta=1$ or $2$.

If $\beta=1$, the mixed coordinates vanish twice at $t_0$.
The $\bigwedge^2 V_B$ coordinate is nonzero there and the
$\bigwedge^2 V'$ coordinate vanishes identically. The Grassmannian
map thus has zero differential at $t_0$. Writing nearby lines as
graphs of linear maps $V_B\to V'$ shows that $d\nu$ has rank
at most one all along $f_{t_0}$. The map to $\PP^4$ obtained by
adjoining $h$ to the four projected coordinates also has differential
of rank at most one at a general point of the fibre. Indeed there
$h\ne0$, so differentiating $h^b=\nu^*G$ in a common affine
chart expresses $dh$ in terms of $d\nu$. By closedness the rank
bound persists at the lift of $p_0$. Yet the tangent to $C'$
maps nontrivially under $d\nu$ and is killed by $dh$, whereas
the fibre tangent has $dh\ne0$ since $h$ cuts the section
transversely. This gives rank two.

\smallskip\noindent
\emph{The double cover of the plane pencil.}
For $\beta=2$ let $\sigma$ be the deck involution. The coplanar lines
$\ell_t$ and $\ell_{\sigma(t)}$ are distinct for general $t$ by
birationality. Their intersection defines two lifts depending
rationally on $t$. The values of $h$ there, taken in a common
ambient frame, are nonzero generically by uniqueness of lifts over
$C$. Their ratio has $b$th power one, hence is constant, and
$\sigma$ exchanges the values. The ratio is therefore a sign
$\epsilon\in\{1,-1\}$.

If $t_1=\sigma(t_0)\ne t_0$, the intersection tends to $P(t_1)$
on the distinct limit lines $B$ and $\ell_{t_1}$. This point
differs from $p_0$ since $P$ is an isomorphism. Its two lifts
lie on the two components over $B$, with $h$ nonzero. The ratio
of the restrictions of $h$ to these components viewed on $B$
is constant since their $b$th powers agree. The limit therefore
identifies this ratio with $\epsilon$, so the squares agree
along $B$.

Finally suppose $\psi$ ramifies at $t_0$. Choose coordinates with
$t_0=\infty$, $\psi(t)=t^2$, $\sigma(t)=-t$ and $P(t)=(1,t,0,0)$.
On the affine parameter line we have
\[
 \ell_t=\langle P(t),R(t)\rangle,\qquad R(t)=(0,p(t),1,t^2)
\]
for a polynomial $p$ of degree four. Indeed the mixed Pl\"ucker
coordinates are $1,t,t^2,t^3$ up to order and a common scalar,
since their homogeneous common factor vanishes only at infinity.
Choose the second spanning vector with last two entries $(1,t^2)$
and subtract a multiple of $P(t)$ to make its first entry zero.
Its second entry is then the $\bigwedge^2 V_B$ coordinate of the
wedge. This proves polynomiality, and the degree is exactly four
since $\ell_\infty=B$.

For finite $t$ the point $C(t)$ misses $B$, so its third coordinate
in the degree-four parametrization never vanishes and is constant.
After scaling we obtain
\[
                  C(t)=(u(t),tu(t)+p(t),1,t^2).
\]
Here $\deg u\le3$ and the second coordinate has degree four since
$C(\infty)=p_0=(0,1,0,0)$. Immersion at infinity forces $\deg u=3$.
Evaluation of $h$ on $P(t)$ gives a section of degree one with its
only zero at infinity, hence a nonzero constant in this affine chart.
Scale it to one. Since $C(t)=u(t)P(t)+R(t)$, the value of $h$ on
$R(t)$ is $-u(t)$. Put $W(t)=(p(t)-p(-t))/(2t)$, an even polynomial.
The vectors $W(t)P(t)-R(t)$ and $W(t)P(-t)-R(-t)$ are equal and
represent the intersection of the paired rulings. Consequently
\[
                    W(t)+u(t)=\epsilon\bigl(W(t)+u(-t)\bigr).
\]
The positive sign forces $u$ to be even, contradicting its degree.
The negative sign forces $u_{\rm even}=-W$, so $tu(t)+p(t)$
is even. The odd part of $u$ is $t(c_3t^2+c_1)$ with $c_3\ne0$.
If $c_1\ne0$, the parametrization identifies two distinct opposite
roots of this polynomial. If $c_1=0$, its differential vanishes
at zero. Both conclusions contradict smooth embeddedness.

Thus if any $m_B=3$ survives, there is only one prime over that
line, and exponent three works there and at all other curves.
Otherwise exponent two works simultaneously at every curve.
Lemma~\ref{lem:descent} now gives the required contradiction.
\end{proof}

\section{Plane sections of geometric genus one}\label{nm:sec:genusone}

\begin{theorem}\label{thm:genusone}
An integral quartic surface of sectional genus one cannot be a
carrier of a smooth rational quartic.
\end{theorem}

Suppose that $S$ is such a carrier of $C$ with companion $G$ of
degree $b$. On the normalization $T$, Lemma~\ref{lem:unique_lift}
gives $C'\simeq C$ and $bC'\sim bH$. We first show that the class
of $C'-H$ has order two. This produces a double structure on $C'$
whose tangent planes constrain the projection $T\to S$.

\subsection{The anticanonical model}
Let $\pi:M\to T$ be the minimal resolution. We also write $H$ for
the pullback to $M$. It is nef with $H^2=4$ and $K_MH=-4$ by
adjunction. All plurigenera vanish, so $M$ is rational or ruled.
In the irrational ruled case a general smooth elliptic section of
$H$ dominates the ruling base, which must therefore be elliptic.
On a model obtained by blowing up a minimal elliptic ruled surface
write
\[
 H=aC_1+cf-\sum_i m_iE_i,\qquad
 K_M=-2C_1-ef+\sum_i E_i
\]
numerically, with $C_1^2=-e$, ruling fibre $f$ and total exceptional
transforms $E_i$. Here $a>0$. At every blowup centre the multiplicity
$m_i$ of the general section is at most $a$, by intersecting its
image on the intermediate surface with the total ruling fibre
through that centre. Thus
\[
 4=H^2=a(-ae+2c)-\sum_i m_i^2
   =4a+\sum_i m_i(a-m_i)
\]
forces $a=1$. The rational strict transform of $C'$ would be
vertical of $H$-degree at most one, contradicting $HC'=4$.

Thus $M$ is rational and Leray gives $H^1(T,\OO_T)=0$.
For a smooth elliptic member $D\in|H|$ avoiding $\Sing T$ use
\[
 0\longrightarrow\OO_T((m-1)H)\longrightarrow\OO_T(mH)
 \longrightarrow\OO_D(mH)\longrightarrow0 .
\]
For $m\ge1$, the last sheaf has degree $4m$ and vanishing $H^1$.
It follows that $H^2(T,(m-1)H)\simeq H^2(T,mH)$ and hence
$H^2(T,\OO_T)=0$ by Serre vanishing. The same sequences give
$h^0(T,H)=5$, $h^1(T,H)=0$ and $h^0(T,2H)=13$.

The complete system $|H|$ defines a morphism to $\PP^4$.
Projection onto the original subsystem gives the normalization
map, so the morphism is finite and birational onto its image.
The image is a nondegenerate quartic lying on at least two independent
quadrics. Two such quadrics have no common component by nondegeneracy
and irreducibility. Their complete intersection equals the image by
degree and unmixedness. The system restricts to the complete degree-four
series on $D$, embedding it as an elliptic normal quartic.
Consequently a general hyperplane section of the image is smooth.
Indeed it is Cohen--Macaulay and its reduced support already has
degree four. Thus the image is regular in codimension one and hence
normal, so we identify it with $T$. Adjunction gives $K_T=-H$.
Since $\chi(\OO_T)=\chi(\OO_M)=1$, Leray gives
$R^1\pi_*\OO_M=0$. The singularities are Gorenstein rational,
hence Du Val, and $K_M=-H$.

\subsection{The exceptional root lattice}
We recall the lattice calculation for degree four
\cite[Ch.~8]{DolgachevBook}. The Picard lattice of $M$ admits
a plane basis $h_0,e_1,\ldots,e_5$ with form
$\operatorname{diag}(1,-1,\ldots,-1)$ and
$K_M=-3h_0+\sum e_i$. Indeed, if a minimal model is a Hirzebruch
surface, replace its section by a translate $u$ by a multiple of
the fibre $f$ so that $u^2=-1$ or $0$. In the first case take
$u+f,u$ as the first two basis vectors. In the second, using
one total exceptional class $E$, take $u+f-E,u-E,f-E$ as the
first three. In both cases the remaining total exceptional classes
complete the basis. In $H^\perp$ the roots $e_i-e_{i+1}$ for
$1\le i\le4$ and $h_0-e_1-e_2-e_3$ give a negative $D_5$ Cartan
matrix. Its determinant has absolute value four, the discriminant
of $H^\perp$ since $H$ is primitive in a unimodular lattice.
Thus $H^\perp\simeq D_5(-1)$.

Let $\Lambda$ be generated by the classes of the exceptional curves
of $\pi$. The strict transform $\widetilde C'$ maps isomorphically
to the smooth curve $C'$. By adjunction $\widetilde C'^2=2$, so
$\delta=\widetilde C'-H$ is a root in $H^\perp$. Pulling back
$bC'\sim bH$ gives $\delta\in\Lambda\otimes\mathbb Q$.
If $\delta\in\Lambda$, pushforward gives $C'\sim H$, contradicting
the arithmetic genus one of a hyperplane section.

Use the even-sum realization of $D_5$ in $\mathbb Z^5$, with
roots $\pm\epsilon_i\pm\epsilon_j$ in the coordinate basis.
Draw an edge $ij$ for each exceptional root supported on $i,j$.
In each connected component change coordinate signs to make the
roots on a spanning tree differences. They generate the zero-sum
lattice there. The presence of any sum root enlarges it to the
even-sum lattice, since such a root has coordinate sum $\pm2$.
A root in the rational span but outside $\Lambda$ must have one
coordinate in each of two distinct even-sum components. Indeed,
if it meets a zero-sum component, both coordinates must lie there
with opposite signs. Each even-sum component uses at least two
coordinates, leaving only sizes $2,2$ or $2,3$ on five coordinates.
Thus the exceptional lattice has type $4A_1$ or $A_3+2A_1$,
and in either case $2\delta\in\Lambda$.

Pushing down gives $2C'\sim2H$. Since $T$ is a complete intersection,
a section cutting $2C'$ lifts to a quadric $h$ in $\PP^4$.
On $T$, $h^b$ and $G^2$ are proportional, having the same divisor
as sections of $\OO_T(2bH)$.

\subsection{The conductor of the projection}
Complete the four projection coordinates $w,x,y,z$ by $t$.
Since the projection centre $p$ lies outside $T$, a defining
quadric has nonzero $t^2$ coefficient. Completing its square and
eliminating $t^2$ from the other gives equations
\[
             t^2=q,\qquad lt=f
\]
with $l$ linear and $q,f$ quadratic downstairs. Birationality gives
$l\ne0$. On $l\ne0$ elimination gives $f^2-l^2q=0$. This polynomial
is nonzero since the image is a surface, and defines $S$ by degree.
In particular $l\nmid f$.

Write $P=\CC[w,x,y,z]$ and put
\[
 A=P/(f^2-l^2q),\qquad \overline A=P[t]/(t^2-q,lt-f).
\]
In the free $P$-module $P[t]/(t^2-q)$ with basis $1,t$,
the ideal of $lt-f$ is generated as a module by $(-f,l)$ and
$(-lq,f)$. Modulo the image of $P$ the relations on $t$ are
therefore exactly $l,f$. This gives
\begin{equation}\label{eq:conductor_seq}
 0\longrightarrow A\longrightarrow\overline A
 \longrightarrow(P/(l,f))(-1)\longrightarrow0.
\end{equation}
The annihilator of the quotient is the conductor $(l,f)A$,
extending to $(l)\overline A$ upstairs. Thus the conductor scheme
is the full plane conic $B=V(l,f)$, possibly a double line.
Its inverse image is given over $B$ by $t^2=q|_B$.

At the generic point of each reduced component of $B$ use a
downstairs trivialization, and denote its residue field by $K$.
The fibre algebra is $K[t]/(t^2-\bar q)$, and $h$ is a unit
there since the image of its support is $C$. If the algebra is
local, the residue of $h^2$ belongs to $K$. This is immediate for
a repeated root. In a quadratic field extension the residue of
$h$ has $b$-th power in $K^\times$, so its conjugate ratio is a
$b$-th root of unity in $\CC$. Conjugating twice shows that the
ratio is $\pm1$. Lemma~\ref{lem:descent} now descends $h^2$ at
such a point even for a nonreduced conductor. If all the fibre
algebras were local, $h^2$ would descend globally and lift to a
quartic companion by the argument following Lemma~\ref{lem:descent}.
This contradicts Corollary~\ref{cor:quartic_pencil}, which used
only the normal case. Hence some component has split generic fibre.

\subsection{The net of quadrics through the ribbon}
Put $R=C'$. It spans $\PP^4$, since otherwise it would be a whole
hyperplane section of $T$ by degree and unmixedness, contrary to
its genus. Thus $R$ is a rational normal quartic. Let $Q_1,Q_2$
define $T$. The complete intersection $Y=V(Q_1,Q_2,h)$ is
Cohen--Macaulay with reduction $R$ and generic multiplicity two.
Its nilradical $\mathcal N$ satisfies $\mathcal N^2=0$ by generic
vanishing and purity. It is a torsion-free rank-one sheaf on $R$
by the same purity, hence a line bundle. Adjunction gives
$p_a(Y)=5$, so $0\to\mathcal N\to\OO_Y\to\OO_R\to0$ gives
$\mathcal N\simeq\OO_{\PP^1}(-6)$. The conormal surjection
$N^*_{R/\PP^4}\twoheadrightarrow\mathcal N$ determines a
normal line subbundle by duality. The embedded tangent plane of
$Y$ is spanned by this direction and the tangent line to $R$.
Indeed the completed local extension by $\mathcal N$ splits by
lifting a uniformizer of $R$, giving embedding dimension two.

Identify the ambient vector space with $H^0(\PP^1,\OO(4))^*$.
At $[s:t]\in\PP^1$, the linear forms vanishing on the tangent
line are the binary quartics divisible by $\ell_{s,t}^2$, where
$\ell_{s,t}$ is a linear form vanishing at $[s:t]$. This gives
\[
 N^*_{R/\PP^4}(1)\simeq H^0(\PP^1,\OO(2))\otimes\OO_{\PP^1}(-2).
\]
The twisted conormal quotient has degree $-6+4=-2$, so it is given
by a constant nonzero functional $(a,b_1,c)$ on binary quadratics.
A change of parameter acts by congruence on its symmetric matrix
$\left(\begin{smallmatrix}a&b_1\\ b_1&c\end{smallmatrix}\right)$
up to scalar. We may take $(a,b_1,c)=(1,0,0)$ or $(0,1,0)$
according as the rank is one or two.

Choose coordinates with $R(v)=(1,v,v^2,v^3,v^4)$. The normal
coordinates of a vector $u$ in this trivialization are
$u_{i+2}-2vu_{i+1}+v^2u_i$ for $i=0,1,2$. A representative of
the chosen direction is
\[
 V(v)=(0,0,a,b_1+2av,c+2b_1v+3av^2).
\]
A basis of the six quadrics containing $R$ is
\[
 \begin{aligned}
 q_2&=z_0z_2-z_1^2,& q_3&=z_0z_3-z_1z_2,\\
 q_4&=z_0z_4-z_2^2,& q'_4&=z_1z_3-z_2^2,\\
 q_5&=z_1z_4-z_2z_3,& q_6&=z_2z_4-z_3^2.
 \end{aligned}
\]
Their directional derivatives at $R(v)$ along $V(v)$ are, in order,
\[
 a,\quad av+b_1,\quad av^2+2b_1v+c,\quad b_1v,\quad b_1v^2+cv,\quad cv^2.
\]
The three independent quadrics $Q_1,Q_2,h$ lie in the kernel of
this derivative map, which has dimension three in either case.
In rank one the kernel is spanned by $q'_4,q_5,q_6$.
These are the minors of the catalecticant matrix in
$z_1,z_2,z_3,z_4$ and cut out the cone over a twisted cubic,
contradicting $\dim Y=1$. We are therefore in rank two, and
the defining quadrics of $Y$ span the net
\begin{equation}\label{eq:uniformnet}
 \mathcal W=\langle z_0z_2-z_1^2,
 z_0z_4-2z_1z_3+z_2^2,z_2z_4-z_3^2\rangle .
\end{equation}
The tangent plane at a finite parameter $v$ is spanned by
$R(v),R'(v),V_0(v)$, where $V_0(v)=(0,0,0,1,2v)$.

\subsection{The split fibre and the projection centre}
\begin{proof}[Proof of Theorem~\ref{thm:genusone}]
Let $B_1$ be a component of $B_{\mathrm{red}}$ with split generic fibre.
It is a smooth line or conic of degree $d\in\{1,2\}$.
On it, $q=L^2$ with $0\ne L\in H^0(B_1,\OO(1))$, since a
rational square root of a regular section has no poles.
The two graphs $D_\pm$ of $\pm L$ are isomorphic to $B_1$.
The restrictions of $h$ to them are nonzero sections of the
same line bundle of degree $2d$, proportional because their
$b$-th powers agree. At each common zero the two points upstairs
lie over a point of $C$ and must coincide by
Lemma~\ref{lem:unique_lift}. All such zeros are therefore zeros of $L$.
Comparing the degrees $2d$ and $d$ gives a point $P_0\in B_1$ with
\[
 m=\ord_{P_0}(h|_{D_+})=\ord_{P_0}(h|_{D_-})>k=\ord_{P_0} L\ge1.
\]

Trivialize by a nonzero downstairs coordinate and write the
lifted arcs at $P_0$ as $A_\pm(u)$, with $u$ a parameter on $B_1$.
Their difference is $2L(u)p$ for a representative of the projection
centre, and they meet at $A_0\in R$. Each $Q\in\mathcal W$ has
values $O(u^m)$ on both arcs. Hence
\[
 Q(A_+)-Q(A_-)=2L(u)\,dQ_{(A_++A_-)/2}(p)
\]
gives $dQ_{A_0}(p)=0$ since $m>k$. Thus $p$ lies in the ribbon
tangent plane. The tangent to either arc lies there as well since
$m\ge2$. Projection of the plane from $p$ is a line containing
both projective tangents at $P_0$. They are well defined since
projection embeds $R$ and both graphs. Consequently
\begin{equation}\label{eq:uniformtangent}
                         T_{P_0}C=T_{P_0}B_1 .
\end{equation}

Take $Q=lt-f$ in the pencil defining $T$. It is the unique
member through $p$. Its polar at $p$ is the nonzero form $l$
up to scalar. On the vector space $p^\perp/\langle p\rangle$,
with orthogonality taken for $Q$, the induced quadratic form
is $-f|_{l=0}$. Hence it defines exactly the conductor conic.

Reversing the parameter if necessary, which preserves the net
\eqref{eq:uniformnet}, take $A_0=R(v)$ with $v$ finite. Since $p$
lies in the ribbon plane but off the tangent line to $R$, write
\[
 p=\alpha R(v)+\beta R'(v)+\gamma V_0(v),\qquad\gamma\ne0.
\]
Write $Q=\lambda q_2+\mu(q_4-2q'_4)+\nu q_6$. The vector $R(v)$ belongs
to the radical of the restriction of $Q$ to the tangent plane.
On the other two vectors its symmetric matrix is
\[
 M_v=-\begin{pmatrix}
 \lambda+2\mu v^2+\nu v^4 & \mu+\nu v^2\\
 \mu+\nu v^2 & \nu
 \end{pmatrix},\qquad \det M_v=\lambda\nu-\mu^2 .
\]
By \eqref{eq:uniformtangent}, the tangent to $C$ lies in the
conductor plane, so the polar pairing of $p$ and $R'(v)$ vanishes.
Thus the first entry of $M_v(\beta,\gamma)^t$ is zero.
The second is zero since $Q(p)=0$ and $\gamma\ne0$. In particular
$\lambda\nu=\mu^2$. The first diagonal entry $Q(R'(v))$ is nonzero,
for otherwise the kernel vector would force all entries of
$M_v$ to vanish, hence $\lambda=\mu=\nu=0$.

In even and odd coordinates the ambient matrix of $Q$ has blocks
\[
 \begin{pmatrix}0&\lambda/2&\mu/2\\ \lambda/2&\mu&\nu/2\\\mu/2&\nu/2&0\end{pmatrix},
 \qquad
 \begin{pmatrix}-\lambda&-\mu\\-\mu&-\nu\end{pmatrix}.
\]
The odd block has rank one. The even block has determinant
$\mu(\lambda\nu-\mu^2)/4=0$ and rank two since $\lambda$ or $\nu$ is
nonzero. Thus $Q$ has rank three. Splitting off a hyperbolic
plane containing the isotropic nonradical vector $p$ shows that
the induced form on $p^\perp/\langle p\rangle$ has rank one.
The conductor is a double line whose reduced support $B_1$ is
the projectivized radical. By \eqref{eq:uniformtangent}, the
image of $R'(v)$ must belong to this radical. This contradicts
$Q(R'(v))\ne0$ and excludes the last possible fibre type.
\end{proof}

\section{Plane sections of geometric genus two}\label{sec:genustwo}

\begin{theorem}\label{thm:genustwo}
Let $C\subset\PP^3_{\CC}$ be a smooth rational quartic and $S$ an
integral quartic surface whose general plane section has geometric
genus two. There is no form $G$ of positive degree with
$(S\cap V(G))_{\rm red}=C$.
\end{theorem}

\begin{proof}
Suppose that such a $G$ exists. We resolve the generic singularity
of $S$ by blowing up a line. The resulting conic bundle has at most
two curves contracted over $C$. Their intersection numbers will
force a section to meet a double fibre in the smooth locus of the
surface.

\subsection*{The conic bundle}
A general plane section has arithmetic genus three, so its total
delta invariant is one. By Bertini it is smooth off the singular
locus of $S$. Each intersection with a singular curve contributes
at least one to the delta invariant. Thus the reduced singular
locus in dimension one is a line $L$, and the general transverse
section is a node or a cusp.

Let $Y=\operatorname{Bl}_L\PP^3$, with hyperplane pullback $H$,
exceptional divisor $E$ and plane-pencil class $f=H-E$.
The strict transform $X\sim4H-2E$ of $S$ cuts a conic on every
fibre of the $\PP^2$-bundle $Y\to\PP^1$. Indeed a whole plane
fibre would be a component of $X$, which is integral and dominates
the base. Let $\eta:X\to S$ be the induced map and $D$ the strict
transform of $C$.

The blowup resolves the general transverse node or cusp. In affine
coordinates with $L=(y=z=0)$, write $z=wy$. The local equation
of $X$ is
\[
 \Phi=F_2(x,1,w)+yF_3(x,1,w)+y^2F_4(1,w),
\]
where $F_i$ is the part of degree $i$ in the normal variables,
with coefficients of homogeneous degree $4-i$ on $L$ before
dehomogenizing. On $E=L\times\PP^1$ the quadratic part $Q_2$
has bidegree $(2,2)$. The positive-dimensional fibres of $\eta$
are precisely the curves $R_p=\{p\}\times\PP^1$ where
$Q_2(p,-)=0$ identically. There are at most two such points $p$.

Any singular curve of $X$ would have to be one of the $R_p$.
If $X$ is singular along $R_p$, then $F_2(p,-)$,
$\partial_x F_2(p,-)$ and $F_3(p,-)$ vanish identically.
The original quartic has multiplicity four at $p$ and is a cone.
Its plane base has geometric genus two. The nonplanar curve $C$
would dominate the normalization of that base, contrary to
Riemann--Hurwitz. Thus $X$ has only isolated singularities and is
normal by Serre's criterion. Each $R_p$ contains at most three
singular points, the common zeros of a binary quadratic and a
binary cubic which do not both vanish identically.

The conic fibration is flat by the relative Cartier description.
Every fibre, including a double line, has $h^0(\OO)=1$ and
$h^1(\OO)=0$ by the plane conic sequence. Cohomology and base
change gives $\chi(\OO_X)=1$. By generic smoothness and Tsen's
theorem the generic conic is a projective line over $\CC(t)$.
Thus $X$ is rational. On a resolution $M\to X$, Leray gives
$\sum_q p_g(X,q)=\chi(\OO_X)-\chi(\OO_M)=0$.
Since $X$ is Gorenstein, all its singularities are Du Val.
Take the minimal resolution, which is crepant. On $Y$ one has
$H^3=1$, $H^2E=0$, $HE^2=-1$, $E^3=-2$. Adjunction gives on $M$,
using pullbacks of the indicated classes,
\[
 H^2=4,\qquad Hf=2,\qquad f^2=0,\qquad K_M=f-H,\qquad K_M^2=0.
\]
Rationality and Noether's formula give $\rho(M)=10$.
The Du Val exceptional curves are independent and orthogonal to
the nondegenerate plane spanned by $H$ and $f$. Hence
\begin{equation}\label{budget}
 \sum_{q\in\Sing X}\mu_q\le8 .
\end{equation}

\subsection*{The companion divisor}
The proper birational map $D\to C$ is finite, hence an isomorphism
since $C$ is smooth. The same holds for its strict transform
$\widetilde D\subset M$. By Lemma~\ref{lem:carrier}, writing
$s=\deg G$, we have
\[
 \operatorname{div}_X(\eta^*G)=sD+\sum_i t_i R_i,\qquad t_i>0,
\]
where the $R_i$ are exactly the contracted curves with images on $C$.
They are disjoint. Put $\lambda_i=t_i/s$, so
$H\sim_{\mathbb Q}D+\sum_i\lambda_iR_i$. Write $k=fD$.
Nonplanarity gives $k\ge1$. Since $fR_i=1$, we obtain
\begin{equation}\label{dichotomy}
 k+\sum_i\lambda_i=2,\qquad \length(C\cap L)=ED=4-k.
\end{equation}
The second equality follows by restricting the blown-up ideal to $C$.
Adjunction gives $\widetilde D^2=2-k$ and $\widetilde R_i^2=-3$,
since $K_M=f-H$ and the $\widetilde R_i$ are smooth rational curves.
If any $R_i$ occurs, $k=1$ and $D$ is a section. It meets $R_i$
in one point $q_i$ since $D\to C$ is an isomorphism and the whole
fibre over $\eta(R_i)$ is $R_i$. Their tangent directions at
$q_i$ are distinct, as $d\eta$ kills the tangent of $R_i$ but is
injective on that of $D$.

\subsection*{Mixed intersections at a Du Val point}
By crepancy, the self-intersection correction $c$ in
Lemma~\ref{lem:ade} is the increase of the self-intersection
number on passing from the strict transform on $M$ to the curve
on $X$. For two smooth curves with distinct tangent directions
at a singular point, let $\alpha,\beta$ denote their local
self-corrections and $\gamma$ their local intersection on $X$.

The ordinary blowup of the point separates the curves and is crepant by
hypersurface adjunction. It is normal. In quadratic rank at least
two the exceptional conic has at most one singular point. In rank
one, write the equation as a square plus a plane germ of order
three, using the Du Val equations. The blowup is smooth off the
finitely many roots of the cubic initial form on the exceptional
double line. Thus in both cases the partial blowup is a hypersurface
with isolated singularities. Its singularities are rational by
Leray, hence Du Val. Resolving them gives the minimal resolution,
since this composite resolution is crepant. The mixed correction
is therefore the inverse Cartan entry for the two marks.

For $A_{n-1}$ at least one mark is an end. Indeed for $n\ge3$
the radical of the quadratic part is a line, and a tangent
outside it gives an end in the coordinates $uv=t^n$. For $A_1$
there is only one vertex. Numbering from the chosen end we get
\begin{equation}\label{mixedA}
 \alpha=(n-1)/n,\qquad \beta=j(n-j)/n,\qquad \gamma=(n-j)/n,
 \qquad 1\le j<n .
\end{equation}
In quadratic rank one, the two directions give different roots of
the cubic initial form. Thus the type is $D_n$ and at least one
root is simple. On the first blowup the exceptional divisor is
$2P$ with $(2P)^2=-2$. Each lifted curve has intersection $1/2$
with $P$ because its multiplicity at the original point is one.
Since the lifts are disjoint, the correction contributed by $P$
is $(1/2)^2/(-P^2)=1/2$ for both self-intersections and the mixed
intersection. At the simple root the strict-transform equation has
nondegenerate quadratic part $U^2+ctv+at^2$ with $c\ne0$.
The resulting $A_1$ contributes another $1/2$ to that self-intersection.
Up to exchange the possibilities therefore satisfy
\[
 \alpha=1,\qquad\beta\in\{1,n/4\},\qquad\gamma=1/2
\]
by Lemma~\ref{lem:ade}.

\subsection*{Zero or one contracted curve}
With no $R_i$ in the divisor we have $D\sim_{\mathbb Q}H$ and $k=2$.
Thus $D^2=4$ and $\widetilde D^2=0$, so the total correction is four.
By Lemma~\ref{lem:degree} the quartic gradient has total vanishing
order at most nine on $C$. At each point over $L$ choose a chart as
above and let $m=\ord_D y$ at that point. If the gradient of $\Phi$
has order $r'$ along $D$ there, differentiating
$F=y^2\Phi(x,y,z/y)$ shows that all partials of $F$ on $C$ have
order at least $m+r'$. Away from $L$ the orders agree. As
$\sum m=2$ by \eqref{dichotomy}, we have $\sum r'\le7$.
Lemma~\ref{lem:ade} and \eqref{budget} now give the contradiction
$0\le8+2\cdot7-6\cdot4=-2$.

With one contracted curve, $H\sim_{\mathbb Q}D+R$ and
$\widetilde D^2=1$, $\widetilde R^2=-3$. Intersecting with $D,R$
gives equal total self-corrections $c=3-DR$. If $q=D\cap R$ is
smooth on $X$, then $DR=1$ and $c=2$. By \eqref{budget} and
$c_p\le\mu_p/2$, all marks on both curves must be $A_1$ points.
This requires four singular points on $R$, exceeding three.
If $q$ has type $A_{n-1}$, the rank required by \eqref{mixedA}
and the remaining marks is at least
\[
 (n-1)+2(c-\alpha)+2(c-\beta)
 =7+\frac n2+\frac2n(j+1-n/2)^2>8 .
\]
For $n=2$ the expression is nine. In type $D_n$ we have
$c=5/2$, $\alpha=1$ and $\beta<n/2$. The required rank exceeds
$n+10-2(1+n/2)=8$.

\subsection*{Two contracted curves}
Now $\lambda_1+\lambda_2=1$. For each $R_i$ write $m_i$ for
the sum of Du Val ranks on it, $a_i$ for the self-correction of
$D$ at $q_i$ (zero at a smooth point), $b_i$ for the total
self-correction of $R_i$ and $g_i=DR_i$. Write $c_D$ for the total
self-correction of $D$. Since $R_i^2=-3+b_i$, $HR_i=0$ and $HD=4$,
\begin{equation}\label{weights}
 \lambda_i=\frac{g_i}{3-b_i},\qquad
 c_D=3-\sum_i\lambda_i g_i,\qquad
 m_1+m_2+2(c_D-a_1-a_2)\le8 .
\end{equation}
Indeed the last inequality uses $c\le\mu/2$ at the marks of $D$
outside the two disjoint curves $R_i$.

Every coefficient of $Q_2$ vanishes at both $p_i=\eta(R_i)$.
Since these coefficients are quadratic on $L$, we have
$Q_2=c(x)P(w)$ for a fixed binary quadratic $P$
and a quadratic $c$ with simple roots. If the general transverse
type is nodal, $P$ has two distinct roots. By the $x$ derivative of
$\Phi$ these are the only possible singularities on each $R_i$.
There $\Phi_{xw}\ne0$ and $\Phi_{ww}=0$, so each singularity
is of type $A$ and $R_i$ has an end mark. In the cuspidal case
$P$ has a double root and each $R_i$ has at most one singularity.

Suppress the index $i$ and put
\[
 \Delta=m-2a+4-2\lambda(5+g).
\]
By \eqref{weights} and the sum of the weights,
$\Delta_1+\Delta_2=m_1+m_2+2(c_D-a_1-a_2)-8\le0$.
We show that $\Delta\ge0$ and determine its equality cases.
Throughout $m\le8$, $b<3$ and $0<\lambda<1$.

\smallskip\noindent
\emph{A smooth intersection point.}
Here $a=0$, $g=1$, so $\Delta=m+4-12/(3-b)$.
In the nodal case write $m=u+v$, assigning rank zero to any
smooth root. Concavity gives
\[
 b=\frac{u}{u+1}+\frac{v}{v+1}\le\frac{2m}{m+2},
 \qquad\Delta\ge\frac{m(m-2)}{m+6}.
\]
At $m=1$ the exact value is $1/5$. Equality $\Delta=0$ requires
$u=v=0$ or $u=v=1$. In the cuspidal case, when $1\le m\le6$,
Lemma~\ref{lem:ade} gives $b\le(m+1)/4$ and
$(m+4)(11-m)>48$. For $m=7,8$ the same list with $b<2$ gives
$b\le15/8$. Thus the cuspidal case has equality only for $m=0$.

\smallskip\noindent
\emph{A common point of type $A_{n-1}$.}
Put $x=g=(n-j)/n$ as in \eqref{mixedA}. If $R_i$ has the end
mark, allow a further end of rank $k\ge0$ on it, taking $k=0$
in the cuspidal case. Then $m=n-1+k$, $a=nx(1-x)$ and
$w=3-b=1+1/n+1/(k+1)$. Consequently
\[
 w\Delta=2(nw-1)x^2-2(nw+5)x+(n+3+k)w .
\]
For $n=2$ substitute $x=1/2$ to obtain $(4+k)w-11/2>0$.
For $n\ge3$ the quadratic is positive, since
\begin{align*}
 &(k+1)^2\bigl(2(nw-1)(n+3+k)w-(nw+5)^2\bigr)\\
 &\quad=2(n+1)k^3+(n^2+4n-24)k^2
       +(4n^2+2n-50)k+4n^2+4n-24\\
 &\quad\ge (k^2-1)(8k-3)+21>0 .
\end{align*}
If $R_i$ has an interior mark, we are in the cuspidal case and
$D$ has the end mark. Now $3\le n\le9$, $m=n-1$, and
\[
 (3-b)\Delta=n(n+1)x^2-(n^2+n+12)x+3(n+1+2/n).
\]
The negative of its discriminant is
$n^3(10-n)+n(12-n)-120>0$, since $n^3(10-n)\ge189$ in this range.

\smallskip\noindent
\emph{A common point of type $D_n$.}
Here $4\le m=n\le8$ and $g=1/2$. If $a=1$ then
$(3-b)\Delta\ge(n+2)(3-n/4)-11/2>0$. Otherwise $b=1$ and
$(3-b)\Delta\ge2(n/2+4)-11/2>0$.

Thus both gaps vanish. The possible weights are $1/3$ and $1/2$,
so their sum forces both to be $1/2$. The transverse type is nodal
and each $R_i$ contains two $A_1$ points away from $D$.
Let $w_1,w_2$ be the roots of $P$. At all four points $(p_i,w_j)$
the derivative $\Phi_y=F_3(p_i,1,w_j)$ vanishes. For fixed $j$
this linear form on $L$ has two distinct zeros and hence vanishes
identically. The fibre over $w_j$ has equation $y^2F_4(1,w_j)=0$,
with nonzero coefficient since no plane is contained in $X$.
It is a double line. On the reduced line the base derivative is
a nonzero multiple of $c(x)$, so the two points already found are
the only singularities of $X$ on that fibre. At a smooth point of
$X$ a local base parameter cuts twice the reduced line and has even
order on any section through that point. But $D$ avoids the two
singularities and is a section, on which that order must be one.
\end{proof}

\section{The degree bound and its scope}\label{sec:conclusion}

\begin{proof}[Proof of Theorem~\ref{thm:quartic_complete}]
First take $k=\CC$. No plane contains $C$. A quadratic equation is
also impossible, since the classes $(1,3)$ and $(1,1)$ on the
quadric of Lemma~\ref{lem:quadric} are not rationally proportional.
Craighero and Gattazzo \cite{CG89} exclude a cubic equation.

Suppose one of the equations has degree four, say $F$. By
Lemma~\ref{lem:carrier}, $S=V(F)$ is integral and smooth at the
generic point of $C$. Theorem~\ref{thm:normal_quartic} excludes
a normal $S$. Otherwise the general plane section has geometric
genus zero, one or two by Section~\ref{sec:normalization}.
Theorems~\ref{nm:thm:genuszero-quartic}, \ref{thm:genusone}
and~\ref{thm:genustwo} exclude these three cases. This proves
the bound over $\CC$.

For an arbitrary algebraically closed $k$ of characteristic zero,
choose a parametrization $\PP^1_k\xrightarrow{\sim} C$ by four
binary quartics. The forms and the parametrization are defined over
a finitely generated extension $k_0$ of $\mathbb Q$ in $k$. The map
is a closed embedding over $k_0$ by faithfully flat descent. Equality
of the two closed supports descends as well, since base change to $k$
is surjective on points. Equality of supports persists under field
extension, as the inverse images of the two closed sets agree. An
embedding $k_0\hookrightarrow\CC$ would thus give a complex example
of the same degrees, proving the assertion.
\end{proof}

\begin{proof}[Proof of Corollary~\ref{cor:macaulay}]
On the Segre quadric the parametrization \eqref{eq:macaulay}
is the graph of the morphism $[s:t]\mapsto[s^3:t^3]$.
It is a closed embedding and the hyperplane bundle pulls back to
$\OO_{\PP^1}(4)$. Apply Theorem~\ref{thm:quartic_complete}.
\end{proof}

\subsection{Local indices and the companion degree}
On a normal surface the least companion degree has a useful local
description once existence is assumed. We spell out the relation
with the Cartier indices, following the divisor class criterion of
Hartshorne and Polini \cite[Proposition~7.1]{HPDiv}.

\begin{proposition}\label{prop:index-degree}
Let $S\subset\PP^3_{\CC}$ be an integral normal surface of degree
$s$, and let $C\subset S$ be a smooth integral curve of degree $d$
admitting a companion. For $p\in C\cap\Sing S$ let $i_p$ be the least
positive integer for which $i_p C$ is Cartier near $p$. Set
\[
 i=\operatorname{lcm}\{i_p:p\in C\cap\Sing S\},
\]
with $i=1$ if the set is empty. Then $s\mid di$, and the possible
companion degrees are precisely the positive multiples of $di/s$.
\end{proposition}
\begin{proof}
A companion of degree $b$ gives $aC\sim bH_S$ for some $a>0$,
where $ad=bs$. Thus the local indices exist and $i\mid a$. The
divisor $iC$ is Cartier on all of $S$. Writing $a=ki$, we obtain
\[
                       k[iC]=b[H_S]\quad\text{in }\operatorname{Pic}(S).
\]
The Picard group of a complete intersection of dimension at least
two is torsion-free and its hyperplane class is indivisible
\cite[Theorem~1.1.8]{CZ}. To apply this, divide the relation by
$\gcd(k,b)$ using torsion-freeness. If $k',b'$ are the resulting
coprime integers, B\'ezout's identity shows that $[H_S]$ is divisible
by $k'$. Hence $k'=1$, so $k\mid b$ and
$iC\sim (b/k)H_S$ with $b/k=di/s$. The corresponding section
lifts to a form on $\PP^3$ by the hypersurface sequence. Its powers
realize all the stated degrees.
\end{proof}

\begin{corollary}\label{cor:quintic}
If a normal quintic surface is a carrier of a smooth rational
quartic, then $5\mid i$ and $i\ge10$. The least companion degree
is $4i/5$, hence is at least eight. In particular the local indices
on the curve cannot all belong to $\{1,5\}$.
\end{corollary}
\begin{proof}
Apply Proposition~\ref{prop:index-degree} with $(s,d)=(5,4)$.
The value $i=5$ would give a quartic companion, contrary to
Theorem~\ref{thm:quartic_complete}.
\end{proof}

For instance this excludes a normal quintic with only ordinary
double points, and also one whose singularities along $C$ are all
of type $A_4$. The local orders of smooth curves at those points
are respectively two and five \cite[Proposition~5.3]{Jaffe}.

\subsection{Intersection estimates in higher degree}

\begin{proposition}\label{prop:higher}
Let $S$ be an integral normal surface of degree $s\ge4$ in $\PP^3_{\CC}$
and suppose a smooth rational quartic $C\subset S$ admits a
companion. With the local invariants of Section~\ref{sec:normal},
\begin{equation}\label{eq:higher}
 \sum c_p=4s-14+\frac{16}{s},\quad
 \sum r_p\le4s-7,\quad
 \sum\nu_p\le\frac{2s^3-6s^2+7s-3}{3}.
\end{equation}
\end{proposition}

\begin{proof}
Intersecting the divisor of a companion with $H_S$ gives
$C\sim_{\mathbb Q}(4/s)H_S$. Thus $C^2=16/s$ and
$K_SC=4(s-4)$. Subtracting the adjunction identity on the
resolution from $C^2+K_SC$ gives the first formula. The normal
derivative lies in $\OO_{\PP^1}(4s-7)^{\oplus2}$ and is nonzero
since $S$ is normal, giving the second.

The same local smoothing argument as in Lemma~\ref{lem:budgets}
bounds the sum of the negative indices by $b_2^-(S_t)$ for a
smooth surface of degree $s$. The tangent bundle sequence gives
$c_2(S_t)=s(s^2-4s+6)$ as a Chern number. Since $q(S_t)=0$,
we have $b_2(S_t)=c_2(S_t)-2$. The Hodge index theorem gives
$b_2^+(S_t)=1+2p_g(S_t)$ with $p_g(S_t)=\binom{s-1}{3}$ by
adjunction. Subtraction gives the last bound.
\end{proof}

\begin{corollary}\label{cor:finite}
Put $N_s=(2s^3-6s^2+7s-3)/3$ and
$L_s=\operatorname{lcm}(1,2,\ldots,N_s+1)$.
If a normal surface of degree $s\ge4$ with only Du Val points
along a smooth rational quartic $C$ admits a companion for $C$,
then it admits one of degree at most $4L_s/s$.
\end{corollary}
\begin{proof}
At a Du Val point $\mu_p=\nu_p\le N_s$. By
\cite[Proposition~5.3]{Jaffe}, the index of a marked
$A_{n-1,j}$ is $n/\gcd(n,j)$. For type $D$ it is two or four,
and for types $E_6$ and $E_7$ it is three and two, respectively.
In every case $i_p\le\mu_p+1$. Hence each $i_p$ divides $L_s$,
and we apply Proposition~\ref{prop:index-degree}.
\end{proof}

This upper bound is uniform in the surface once $s$ is fixed.
The corresponding intersection estimates explain why degree five
requires further information. For a normal quintic carrier we get
\[
 \sum c_p=46/5,\qquad \sum r_p\le13,\qquad \sum\nu_p\le44 .
\]
The upper bound on $\sum\Theta_p$ is now $74/5$. The strict local
inequality $\Theta_O>1$ used for a quartic would no longer suffice.

\subsection{A bound in degree five}

For quintics the sum of the corrections has denominator five.
If the denominator of a local correction contains a larger power of
a prime than occurs in the sum, that power must occur at another
point. We use this observation to sharpen Corollary~\ref{cor:finite}.

\begin{proposition}\label{prop:quintic-bound}
Suppose a normal quintic surface is a carrier of a smooth rational
quartic $C$ and has only Du Val points along $C$. Its least companion
degree $b_{\min}$ satisfies
\[
             8\le b_{\min}\le672,\qquad 4\mid b_{\min}.
\]
\end{proposition}

\begin{proof}
Use the notation of Proposition~\ref{prop:index-degree}, with $x$
denoting a singular point on $C$. For each prime $q$ dividing $i$
let $Q=q^{v_q(i)}$ be its full power in $i$. Define
\[
 t_Q=
 \begin{cases}
 1 & Q=5,\\
 3 & q\equiv3\pmod 4,\\
 2 & \text{otherwise}.
 \end{cases}
\]
We claim that
\begin{equation}\label{eq:prime-cost}
 \sum_{Q}t_Q(Q-1)\le\sum_{x\in C\cap\Sing S}\mu_x\le44 .
\end{equation}
The second inequality holds by \eqref{eq:higher}, since
$\mu_x=\nu_x$ at the points in the sum.

We prove the first by assigning integers $w_{x,Q}$ which vanish
unless $Q\mid i_x$. When $Q\mid i_x$ and $x$ is of type $A_{n-1}$,
put
\[
 w_{x,Q}=
 \begin{cases}
 t_Q & qQ\mid n,\\
 2 & qQ\nmid n,\ n\ne Q,\ t_Q=3,\\
 1 & \text{otherwise}.
 \end{cases}
\]
At a point of type $D$ or $E$ with $Q\mid i_x$, put $w_{x,Q}=t_Q$,
except that for index four in type $D$ we put $w_{x,4}=1$.

First we verify the local inequality
\begin{equation}\label{eq:prime-local}
                  \sum_Q w_{x,Q}(Q-1)\le\mu_x .
\end{equation}
In types $D,E$ this follows from the indices listed above. In
particular an $E_6$ point contributes $3(3-1)=6$, and an index-four
point contributes three. In type $A_{n-1}$ factor $n$ into its full
prime powers $v$. If $qQ\mid n$, the corresponding factor
$v\ge qQ$ satisfies $v-1\ge t_Q(Q-1)$ since $t_Q\le q$.
If $n$ is a prime power, the only other possibility with a nonzero
contribution is $n=Q$, which contributes $n-1$.

For at least two distinct prime factors we use
\[
       n-1\ge\sum_v(v-1)+\sum_{v\ {\rm odd}}(v-1).
\]
Indeed, expand $\prod_v(1+(v-1))$. If an even factor occurs,
its pairwise products with the odd factors give the second sum.
If all factors are odd, the product of the first two differences
dominates their sum since each is at least two. Pairing each
remaining difference with the first covers the rest. This proves
\eqref{eq:prime-local}, since a second copy of $Q-1$ for $v=Q$
can be required only for an odd factor.

We next show $\sum_x w_{x,Q}\ge t_Q$. This is automatic for $Q=5$.
Suppose the inequality fails. At any contributing $A_{n-1,j}$
point we then have $v_q(n)=v_q(Q)$ and $q\nmid j$ by the index
formula. Consequently $c_x=j(n-j)/n$ has denominator divisible by
$Q$ in lowest terms. The only other possible contributing type is
$D_n$ with $n$ odd and index four, where $c_x=n/4$ has the same
property. At every point the denominator of $c_x$ divides $i_x$,
as is also clear from the pullback of $i_x C$ on the crepant
resolution. Thus a single contributing point is impossible, since
the denominator of $\sum_x c_x=46/5$ is not divisible by $Q$.

There must therefore be two contributing points, both of weight
one, and $t_Q=3$. By construction both have type $A_{Q-1}$.
Writing $j_1,j_2$ for the marks, multiply the correction identity
by $Q$ and reduce modulo $q$. All other terms vanish modulo $q$,
so $j_1^2+j_2^2\equiv0\pmod q$. Both marks are units modulo $q$,
contradicting $q\equiv3\pmod4$. Summing \eqref{eq:prime-local}
now proves \eqref{eq:prime-cost}.

By Corollary~\ref{cor:quintic}, $5\mid i$. A factor $Q\ge25$ for
$q=5$ would alone require at least $48$, so $v_5(i)=1$. The
remaining terms in \eqref{eq:prime-cost} sum to at most $40$.
Among primes at least seven only $7,11,13,17$ are possible,
each to the first power. The two smallest contributions are
$18$ and $24$, so at most one occurs. Write
$i=5P\,2^a3^b$, where $P$ is this prime or one. The remaining
inequality is $2(2^a-1)+3(3^b-1)\le R$, with $R$ as below.
For each column it suffices to take $b=0,1,2$ and the largest
power of two allowed for that $b$.
\[
\begin{array}{c|rrrrr}
 P & 1 & 7 & 11 & 13 &17\\ \hline
 R & 40 &22 &10 &16 &8\\
 \max 2^a3^b & 72 &24 &6 &12 &6\\
 \max (5P\,2^a3^b) &360 &840 &330 &780 &510
\end{array}
\]
Thus $i\le840$. Since $b_{\min}=4i/5$, the result follows.
\end{proof}

The bound concerns the least degree on a fixed surface. It gives
no existence assertion for any of the integers in the range.

\subsection{The remaining degree questions}
For a curve admitting two set-theoretic equations define
\[
 a(C)=\min_{V(F,G)_{\rm red}=C}\min\{\deg F,\deg G\}.
\]
Taking powers of a given pair makes both degrees arbitrarily large
without changing the support. The minimum in this definition is
therefore essential. Theorem~\ref{thm:quartic_complete} yields
$a(C)\ge5$ whenever $a(C)$ is defined for a smooth rational quartic.

\begin{question}
Can a quintic surface be a carrier of a smooth rational quartic?
\end{question}

\begin{question}
Can one give an effective numerical upper bound for $a(C_0)$,
conditional only on the existence of a two-equation presentation
of Macaulay's curve in characteristic zero?
\end{question}

Such a bound would leave finitely many choices for the smaller
degree. One would still need to control the other equation as the
surface varies. Corollary~\ref{cor:finite} does this for normal
surfaces with Du Val points along the curve. For nonnormal surfaces,
the orders in \eqref{eq:min-degree} can also depend on the gluing
along the conductor. We leave the existence of two equations for
$C_0$ unresolved.

\section*{Supplementary calculations}
The proofs above use no computer enumeration. The supplementary
files give reproducible checks of numerical and polynomial identities.
The script \nolinkurl{verify_local_identities.py} checks the marked
Du Val estimates in the relevant rank ranges.
The script \nolinkurl{verify_ribbon.py} checks the directional
derivatives and the two matrix computations in
Section~\ref{nm:sec:genusone}. The script
\nolinkurl{verify_two_fibres.py} independently checks the numerical
possibilities in \eqref{weights} by exact rational arithmetic.
The geometric exclusion of the equality case is given at the end
of Section~\ref{sec:genustwo}. Finally,
\nolinkurl{verify_quintic_indices.py} checks the local inequalities,
the denominator argument and the table in
Proposition~\ref{prop:quintic-bound}.

\section*{Use of artificial intelligence}
The author used ChatGPT (OpenAI) to explore proof strategies, develop
intermediate arguments, perform symbolic calculations, prepare and
test the supplementary scripts, and draft and revise the manuscript.
The author is responsible for the mathematical arguments, attribution
and final text.

\end{document}